\documentclass[a4paper,10pt,reqno]{amsart}
\usepackage{xcolor}
\usepackage{tabularx}
\usepackage{ltablex}
\usepackage{caption}
\usepackage{microtype}
\usepackage{tikz}
\usetikzlibrary{cd}
\usetikzlibrary{shapes.geometric}
\usetikzlibrary {shapes.misc}
\usetikzlibrary{positioning}
\usetikzlibrary{patterns}
\usetikzlibrary{calc}
\usepackage{contour}
  \contourlength{2pt}
  \contournumber{120}

\usepackage[hypertexnames=false,linktoc=all]{hyperref}

\usepackage[poorman]{cleveref}
\crefname{thm}{Theorem}{Theorems}
\crefname{dfn}{Definition}{Definitions}
\crefname{lem}{Lemma}{Lemmas}
\crefname{pro}{Proposition}{Propositions}
\crefname{cor}{Corollary}{Corollaries}
\crefname{ex}{Example}{Examples}
\crefname{rem}{Remark}{Remarks}
\crefname{prob}{Problem}{Problems}
\crefname{conj}{Conjecture}{Conjectures}
\crefname{equation}{equation}{equations}
\crefname{conv}{Convention}{Conventions}
\crefname{section}{\S\!}{\S\S\!}
\crefname{subsection}{\S\!}{\S\S\!}
\crefname{Question}{Question}{Questions}
\newcommand{\wt}{\widetilde}
\newcommand{\wh}{\widehat}

\newcommand{\ol}{\overline}

\newcommand{\Irr}{\mathrm{Irr}}
\usepackage{color}

\usepackage{comment}
\usepackage{enumerate}
\usepackage{enumitem}
\usepackage{latexsym}
\usepackage{amscd}
\usepackage{amsmath}
\usepackage{amssymb}
\usepackage{mathrsfs}

\usepackage{array}
\usepackage{amsthm}
\usepackage{float}
\usepackage{placeins}
\usepackage{graphicx}
\usepackage{subfigure}
\theoremstyle{plain}
\newtheorem{theorem}{Theorem}[section]
\newtheorem{corollary}[theorem]{Corollary}
\newtheorem{lemma}[theorem]{Lemma}
\newtheorem{definition-lemma}[theorem]{Definition-Lemma}

\newtheorem{proposition}[theorem]{Proposition}
\newtheorem{conjecture}[theorem]{Conjecture}

\newtheorem{maintheorem}{Theorem}

\theoremstyle{definition}
\newtheorem{definition}[theorem]{Definition}
\newtheorem{remark}[theorem]{Remark}

\newtheorem{example}[theorem]{Example}

\numberwithin{equation}{section}
\numberwithin{figure}{section}
\numberwithin{table}{section}

\usepackage{prettyref}

\newrefformat{th}{Theorem~\ref{#1}}
\newrefformat{cr}{Corollary~\ref{#1}}
\newrefformat{lm}{Lemma~\ref{#1}}
\newrefformat{dl}{Definition-Lemma~\ref{#1}}
\newrefformat{cl}{Claim~\ref{#1}}
\newrefformat{sl}{Sublemma~\ref{#1}}
\newrefformat{pr}{Proposition~\ref{#1}}
\newrefformat{cj}{Conjecture~\ref{#1}}
\newrefformat{st}{Step~\ref{#1}}
\newrefformat{sc}{Section~\ref{#1}}
\newrefformat{df}{Definition~\ref{#1}}
\newrefformat{rm}{Remark~\ref{#1}}
\newrefformat{q}{Question~\ref{#1}}
\newrefformat{pb}{Problem~\ref{#1}}
\newrefformat{cd}{Condition~\ref{#1}}
\newrefformat{eg}{Example~\ref{#1}}
\newrefformat{he}{Heore~\ref{#1}}
\newrefformat{fg}{Figure~\ref{#1}}
\newrefformat{tb}{Table~\ref{#1}}

\newrefformat{mthm}{Theorem~\ref{#1}}

\newdimen\argwidth
\def\db[#1\db]{%
 \setbox0=\hbox{$#1$}\argwidth=\wd0
 \setbox0=\hbox{$\left[\box0\right]$}
  \advance\argwidth by -\wd0
 \left[\kern.3\argwidth\box0 \kern.3\argwidth\right]}

\newcommand{\diag}{\operatorname{diag}}

\renewcommand{\det}{\operatorname{det}}

\newcommand{\Aut}{\operatorname{Aut}}

\newcommand{\Sym}{\operatorname{Sym}}

\newcommand{\GL}{GL}

\newcommand{\SL}{SL}

\newcommand{\Supp}{\operatorname{Supp}}

\newcommand{\Pic}{\operatorname{Pic}}

\newcommand{\Hom}{\operatorname{Hom}}

\newcommand{\Spec}{\operatorname{Spec}}
\newcommand{\Proj}{\operatorname{Proj}}
\newcommand{\Amp}{\operatorname{Amp}}
\newcommand{\Nef}{\operatorname{Nef}}

\newcommand{\bA}{\ensuremath{\mathbb{A}}}

\newcommand{\bC}{\ensuremath{\mathbb{C}}}

\newcommand{\bF}{\ensuremath{\mathbb{F}}}

\newcommand{\bP}{\ensuremath{\mathbb{P}}}
\newcommand{\bQ}{\ensuremath{\mathbb{Q}}}
\newcommand{\bR}{\ensuremath{\mathbb{R}}}

\newcommand{\bZ}{\ensuremath{\mathbb{Z}}}

\newcommand{\scL}{\ensuremath{\mathcal{L}}}
\newcommand{\scM}{\ensuremath{\mathcal{M}}}
\newcommand{\scN}{\ensuremath{\mathcal{N}}}
\newcommand{\scO}{\ensuremath{\mathcal{O}}}

\newcommand{\scR}{\ensuremath{\mathcal{R}}}

\newcommand{\frakM}{\ensuremath{\mathfrak{M}}}

\newcommand{\scrC}{\ensuremath{\mathscr{C}}}

\newcommand{\fhat}{\widehat{f}}

\newcommand{\uhat}{\widehat{u}}

\newcommand{\Ghat}{\widehat{G}}

\newcommand{\Vhat}{\widehat{V}}

\newcommand{\Xhat}{\widehat{X}}

\newcommand{\xto}{\xrightarrow}
\newcommand{\lto}{\longrightarrow}

\newcommand{\hto}{\hookrightarrow}

\newcommand{\dto}{\dashrightarrow}

\makeatletter
\newcommand{\xleftrightarrows}[2][]{\mathrel{
 \raise.40ex\hbox{$
       \ext@arrow 3095\leftarrowfill@{\phantom{#1}}{#2}$}
 \setbox0=\hbox{$\ext@arrow 0359\rightarrowfill@{#1}{\phantom{#2}}$}
 \kern-\wd0 \lower.40ex\box0}}

\newcommand{\xrightleftarrows}[2][]{\mathrel{
 \raise.40ex\hbox{$\ext@arrow 3095\rightarrowfill@{\phantom{#1}}{#2}$}
 \setbox0=\hbox{$\ext@arrow 0359\leftarrowfill@{#1}{\phantom{#2}}$}
 \kern-\wd0 \lower.40ex\box0}}
\newcommand{\xleftrightarrow}[2][]{
     \ext@arrow 0055{\leftrightarrowfill@}{#1}{#2}
}
\def\leftrightarrowfill@{
 \arrowfill@\leftarrow\relbar\rightarrow
}  
\makeatother

\crefname{theorem}{Theorem}{Theorems}
\crefname{maintheorem}{Theorem}{Theorems}
\Crefname{maintheorem}{Theorem}{Theorems}
\crefname{proposition}{Proposition}{Propositions}
\crefname{lemma}{Lemma}{Lemmas}
\crefname{corollary}{Corollary}{Corollaries}
\crefname{definition}{Definition}{Definitions}
\crefname{remark}{Remark}{Remarks}
\crefname{example}{Example}{Examples}
\crefname{conjecture}{Conjecture}{Conjectures}

\newcommand{\Tot}{\operatorname{Tot}}
\newcommand{\Exc}{\operatorname{Exc}}
\newcommand{\Reg}{\bC[G]}

\title[Moduli spaces of $G$-constellations and birational geometry]{Moduli spaces of $G$-constellations and birational geometry of quotient surfaces}
\author[S. Nimura]{Shu Nimura}
\address{Graduate School of Mathematics, Nagoya University, Furocho, Chikusa-ku, Nagoya, 464-8602, Japan}
\email{shu.nimura.c6@math.nagoya-u.ac.jp}
\makeatletter
\@namedef{subjclassname@2020}{\textup{2020} Mathematics Subject Classification}
\makeatother
\begin{document}
\begin{abstract}
We prove Ishii's conjecture, a non-crepant analogue of the
Craw--Ishii conjecture, for every finite subgroup
$G\subset\GL_2(\bC)$: a resolution of $\bC^2/G$ is a moduli space
of stable $G$-constellations if and only if it is dominated by the
maximal resolution of the quotient pair $(\bC^2/G,B)$, where $B$ is the
boundary divisor determined by the quotient map.
More generally, we prove that a normal surface projective and birational over $\bC^2/G$ is 
the normalized coherent component of a moduli space of semistable $G$-constellations if and only if it is dominated by the maximal resolution.
We also realize birational contractions of these resolutions
by variation of geometric invariant theory.
\end{abstract}
\maketitle

\section{Introduction}
\subsection{Ishii's conjecture and main results}\label{sec:intro-results}
The philosophy underlying the DK hypothesis is that comparisons of canonical divisors 
should be reflected in relationships between derived categories \cite{BondalOrlov,KawamataDK}. 
Motivated by this philosophy, Kawamata established a derived McKay correspondence for finite
subgroups of $\GL_3(\bC)$, describing the derived category of the
quotient stack by a semiorthogonal decomposition involving a
maximal $\bQ$-factorial terminalization
\cite{KawamataDerivedMcKay}. Motivated by this result, Ishii proposed
a characterization of resolutions arising as moduli
spaces of $G$-constellations in terms of the discrepancies of the
quotient pair \cite{Ishii}.

Let $G\subset\GL(V)$ be finite, with $V=\bC^2$, and set $X:=V/G$.
A $G$-constellation on $V$ is a $G$-equivariant coherent sheaf whose
space of global sections is the regular representation of $G$.
For a generic King stability parameter $\theta$, the fine moduli space
$\scM_\theta(V)$ of $\theta$-stable $G$-constellations is a projective
resolution of $X$ \cite[Theorem 3]{Ishii}, which need not be minimal.
It is natural to ask which resolutions of $X$ arise as $\scM_{\theta}(V)$ by varying $\theta$.

To state Ishii's conjecture, 
let $B$ be the boundary divisor determined by the quotient map $\pi:V\to X$,
so that $K_V=\pi^*(K_X+B)$. 
Among resolutions of $X$ with nonpositive exceptional
discrepancies over $(X,B)$, there is a unique maximal one
under domination, denoted by $Y_{\max}\to X$; see \cref{def:maximal-resolution} for more details.
\begin{conjecture}[Ishii, \cite{Ishii}]\label{conj:ishii}
For any resolution of singularities $Y\to X$, there is a generic
King parameter $\theta$ with $Y\simeq\scM_\theta(V)$ over $X$
if and only if there is a morphism $Y_{\max}\to Y$ over $X$.
\end{conjecture}

Ishii proved the ``only if'' direction for arbitrary finite $G$, and
the converse when $G$ is abelian or when $G$ is small, meaning that $G$ contains
no pseudoreflections \cite{Ishii}.
For groups containing reflections, Capellan proved the conjecture
for dihedral reflection groups \cite{Capellan}.
For these groups, the author gave a purely
two-dimensional proof by relating Ishii's conjecture
to Toda's theory of Bridgeland stability conditions
on surfaces \cite{TodaSurfaces,NimuraDihedral}.
Our first result establishes this characterization for every finite
subgroup of $\GL_2(\bC)$.

\begin{maintheorem}[=\cref{thm:canonical-criterion}]\label{thm:main}
\Cref{conj:ishii} holds for every finite subgroup
$G\subset\GL_2(\bC)$.
\end{maintheorem}

Several equivalent formulations are given in \cref{thm:canonical-criterion}.
For a finite abelian subgroup $G\subset\SL_3(\bC)$,
Craw--Ishii proved that every projective crepant resolution
of $\bC^3/G$ is isomorphic to $\scM_\theta(\bC^3)$ for some
generic $\theta$, and realized flops by varying King stability
\cite{CrawIshii}.
Yamagishi extended these results to arbitrary finite subgroups of $\SL_3(\bC)$ \cite{Yamagishi}.
For a finite subgroup $G\subset\SL_n(\bC)$ with $n=2,3$,
any resolution of $\bC^n/G$ dominated by a crepant resolution is itself crepant. 
Thus, \cref{thm:main} can be regarded as a
non-crepant analogue in dimension two of the Craw--Ishii conjecture.
For other related results, see, for example,
\cite{WemyssHomological,IyamaWemyss,IshiiUedaDimer,NollaSekiya,
YamagishiSlodowy,BellamyCraw,BellamyCrawSchedler}, 
and \cite{IshiiGHilb,Kedzierski,JungTerminal}
for non-crepant moduli constructions.

Allowing non-generic stability parameters extends Ishii's
characterization from smooth resolutions to normal birational
models. Let $\frakM_\theta(V)$ be the reduced closure of the
free-orbit locus in the coarse moduli space of $\theta$-semistable
$G$-constellations, and let $\frakM_\theta(V)^\nu$ be its
normalization.
Our second main result gives the following characterization,
parallel to \cref{conj:ishii}.

\begin{maintheorem}[=\cref{cor:normal-models}]\label{thm:main-normal-models}
For any projective birational morphism $Y\to X$ with $Y$ normal,
there is a (possibly non-generic) King parameter $\theta$ with
$Y\simeq\frakM_\theta(V)^\nu$ over $X$
if and only if there is a morphism $Y_{\max}\to Y$ over $X$.
\end{maintheorem}

This statement is also interpreted as a non-crepant analogue of a result due to Yamagishi; 
see \cref{cor:threefold-normal-models}.
To the author's knowledge, this is new even when $G$ is small.

\vskip\baselineskip
We also show that any contraction $Y\to Y'$ can be realized by variation of GIT,
following Yamagishi's results for flops and contractions of crepant resolutions of three-dimensional Gorenstein quotient singularities \cite{Yamagishi}.
Sequences of blowdowns are realized by crossing walls
(\cref{thm:path}), while more general contractions may require
parameters on faces of higher codimension (\cref{thm:contraction}).

Wall-crossings between these surface moduli spaces are closely related
to threefold wall-crossings: 
for generic stability parameters, the total space of $\omega_{\scM_\theta(\bC^2)}$ is an open subset of $\scM_\theta(\bC^3)$
(\cref{prop:forgetful}(3)).
We use this relation both to prove
\cref{thm:main,thm:main-normal-models}
and to classify surface wall-crossings.
When a curve is contracted on the surface, its self-intersection
determines the type of the corresponding threefold wall contraction;
see \cref{lem:surface-wall-curves,thm:surface-wall-types}.

\subsection{A noncommutative perspective}\label{sec:intro-noncommutative}
The skew group algebra $\mathbb C[V]\rtimes G$ naturally arises as an example of an (untwisted) ramified noncommutative crepant resolution in the sense of Ingalls--Yasuda \cite{IngallsYasuda}.
Its log centre is precisely the quotient pair \((X,B)\): 
the centre determines $X=V/G$, while the ramification indices determine the boundary divisor $B$.
More generally, the log centre of a ramified NCCR is klt \cite[Theorem 5.3]{IngallsYasuda}.
Conversely, every two-dimensional klt pair with standard coefficients, 
i.e., coefficients belonging to $\{1-1/n\mid n\in\bZ_{>0}\}$, is locally analytically
isomorphic to a quotient pair $(\bC^2/G,B)$ of the form considered in \cref{conj:ishii} \cite[Proposition 2.3(2)]{KawamataLogCrepant}.

We compare our setting with earlier works.
If $G\subset\SL_2(\bC)$, then $\bC[V]\rtimes G$ is a noncommutative crepant resolution (NCCR) of the du Val singularity $X$.
If $G\subset\GL_2(\bC)$ is small, i.e., $B=0$, then $\bC[V]\rtimes G$ is still an NCCR of the possibly non-Gorenstein quotient singularity $X$ in the sense of Iyama--Wemyss \cite[Definition 1.2]{IyamaWemyssNCBO},
and the moduli spaces $\scM_\theta(V)$ are resolutions of $X$ that are not necessarily crepant.
In these cases, there are numerous works on representation theory and birational geometry.
Our target is more general: we allow $G$ to contain pseudoreflections, so that $B$ may be nonzero.
In this generality, a version of the derived McKay correspondence was established by Kawamata \cite[Theorem 4]{KawamataToricIII}.
Moreover, in the extremal case where $G$ is generated by pseudoreflections, $X$ is already smooth and $B\neq 0$.
Even in this case, the Cohen--Macaulay representation theory on $B_{\mathrm{red}}$ and its relation to the representation theory of $G$ were studied by Buchweitz--Faber--Ingalls \cite{BuchweitzFaberIngalls}.
We hope that our results will provide a new perspective on the representation theory of ramified NCCRs and their applications to birational geometry.

For a nontrivial small group $G$, consider Wemyss's reconstruction algebra \cite{WemyssGL2}.
The minimal resolution of $X$ is the fine moduli space of its $0$-generated representations with dimension vector given by the ranks of the indecomposable summands of the tilting bundle (see \cite[Theorem 4.5]{WemyssTypeA} for cyclic $G$ and \cite[Corollary 5.4.5]{Karmazyn} in general).
See \cite{VdBFlops} for the tilting construction and \cite{CrawItoKarmazyn} for partial resolutions.
While the moduli spaces of $G$-constellations $\scM_\theta(\bC^2)$ are smooth for every generic stability parameter \cite[Theorem 3]{Ishii},
moduli spaces for reconstruction algebras can be reducible even if we take generic stability parameters \cite[Remark 4.6]{WemyssTypeA}.
It would be interesting to study how we can relate these two constructions of resolutions.

\subsection{Strategy of the proof}\label{sec:intro-strategy}
The central geometric object in the proof is the total space $\Tot(\omega_Y)$ of
the canonical bundle of a resolution $f:Y\to X$.
If $Y$ is dominated by $Y_{\max}$, then we can embed $Y$ into a projective crepant resolution $W\to \Tot(\omega_V)/G\cong \bC^3/G$.
By applying Yamagishi's result on the Craw--Ishii conjecture, we can find a generic $\theta$ so that $W\cong \scM_\theta(\Tot(\omega_V))$.
Then, the original surface $Y$ is recovered as the moduli space of $\theta$-stable $G$-constellations on $V\subset \Tot(\omega_V)$, proving \cref{conj:ishii}.
The use of the canonical bundle is already implicit in Ishii's
proof in the abelian case \cite{Ishii}.
Our approach is also inspired by Van den Bergh's work on
crepant resolutions and NCCRs of del Pezzo cones \cite[\S7]{VdBNCCR}. 

As in the proof of \cref{conj:ishii}, 
we use the same connection between surface geometry and crepant threefold geometry
to study surface contractions and wall-crossings.
By lifting surface contractions to the threefold setting,
we can apply Yamagishi's results on the realization of flops and contractions by variation of GIT.
Our approach relies heavily on Yamagishi's results.

\subsection{Organization of the paper}\label{sec:intro-organization}
We prove \cref{thm:main} in \cref{sec:canonical-moduli}.
In \cref{sec:wallcrossing}, we classify surface
wall-crossings and realize birational contractions by
variation of stability, from which we deduce
\cref{thm:main-normal-models}.

\begingroup
\renewcommand{\addcontentsline}[3]{}
\FloatBarrier
\subsection*{Conventions}
All varieties are integral, separated and of finite type over $\bC$.
A resolution is projective over its target.
For a line bundle $L$ on a variety $Z$, we write
\[
 \Tot(L)=\Spec_Z\Sym(L^{-1}).
\]
Thus a homomorphism of line bundles $L\to M$ induces a morphism $\Tot(L)\to\Tot(M)$.
\par\endgroup

\begingroup
\renewcommand{\addcontentsline}[3]{}
\section*{Acknowledgements}
The author would like to express his sincere gratitude to Akira Ishii for his continuous encouragement and support.
This work was financially supported by JST SPRING, Grant Number JPMJSP2125. 
The author would also like to thank the “THERS Make New Standards Program for the Next Generation Researchers.”
\par\endgroup

\begingroup
\renewcommand{\addcontentsline}[3]{}
\section*{Disclosure of AI use}
The author used ChatGPT and Codex (OpenAI) for mathematical discussions, 
including the development of some of the technical arguments, and for assistance with manuscript preparation. 
The author takes full responsibility for the mathematical content and presentation of this paper.
\par\endgroup

\section{Canonical bundles and Ishii's conjecture}\label{sec:canonical-moduli}
To prove \cref{thm:main}, we establish the equivalences in
\cref{thm:canonical-criterion}, using \cref{prop:regularity,prop:surface-compactification}
and the argument at the end of this section.
We first introduce the notation and background needed to state the theorem.

Let $V=\bC^2$ and let $G\subset\GL(V)$ be finite. Set
\[
 X:=V/G,\qquad \wh{V}=\Tot(\omega_V)=V\oplus\bigwedge^2V^*,\qquad
 \wh{X}:=\wh{V}/G.
\]
We identify $G\subset GL_2(\bC)$ with the image in $SL(\Vhat)$
\[
 \wh{G}:=\{\diag(g,\det(g)^{-1}):g\in G\}.
\]
Let $\pi:V\to X$ be the natural quotient map. We define a $\bQ$-divisor $B$ on $X$ by
\[
 B:=\sum_j\left(1-\frac1{m_j}\right)B_j,
\]
where $B_j$ runs over the irreducible components of the branch divisor of $\pi$,
and $m_j$ is the order of the pointwise stabilizer in $G$ of an irreducible
component of $\pi^{-1}(B_j)$.
This choice of $B$ is equivalent to the condition $K_V=\pi^*(K_X+B)$. 
For a projective resolution $f:Y\to X$,
let $B_Y$ be the strict transform of $B$ on $Y$, and write
\begin{equation}\label{eq:disc}
 K_Y+B_Y=f^*(K_X+B)+\sum_Ea_EE.
\end{equation}
\begin{definition}\label{def:maximal-resolution}
A resolution $f_{\max}:Y_{\max}\to X$ is called the
\emph{maximal resolution} of $(X,B)$ if it is maximal under
domination over $X$ among the resolutions satisfying $a_E\leq0$
for every exceptional prime divisor $E$ in \eqref{eq:disc}.
\end{definition}
In this surface setting, the maximal resolution exists and is unique
up to isomorphism over $X$; see \cite{KollarShepherdBarron} and \cite[Theorem 17]{KawamataDerivedMcKay}.
By definition, for any projective resolution $f:Y\to X$, we have
\begin{equation}\label{eq:max}
 \text{$Y_{\max}$ dominates $Y$}
 \quad\Longleftrightarrow\quad a_E\leq0\text{ for every exceptional divisor }E.
\end{equation}

For a projective resolution $f:Y\to X$, put $\wh{Y}:=\Tot(\omega_Y)$.
Choose a sufficiently small dense open subset $X^\circ\subset X$
over which the resolution is an isomorphism and the quotient map
is \'etale. The natural identification of canonical bundles induces an
isomorphism $\wh{Y}|_{X^\circ}\simeq\wh{X}|_{X^\circ}$, and hence a
natural birational map $\fhat:\wh{Y}\dto\wh{X}$.
In this section, we will prove the following criterion.

\begin{theorem}\label{thm:canonical-criterion}
Let $G\subset\GL_2(\bC)$ be finite and let $f:Y\to X=\bC^2/G$ be a projective resolution. Put $\wh{Y}:=\Tot(\omega_Y)$. The following conditions are equivalent:
\begin{enumerate}
\item $Y$ is dominated over $X$ by the maximal resolution of $(X,B)$;
\item the natural birational map $\fhat:\wh{Y}\dto \wh{X}$ is regular;
\item there exist a projective crepant resolution $h:W\to \wh{X}$ and an open immersion $i:\wh{Y}\hto W$ such that $h\circ i=\fhat$;
\item there is a generic King parameter $\theta$ such that $Y\simeq \scM_\theta(V)$ over $X$.
\end{enumerate}
In particular, \cref{conj:ishii} holds for every finite subgroup of $\GL_2(\bC)$.
\end{theorem}

\subsection{From surface resolutions to crepant threefold resolutions}
\label{sec:compactification}

In this subsection, we prove the equivalence of (1), (2) and (3)
in \cref{thm:canonical-criterion}.

Let $r$ be the order of the determinant character of $G$.
Then $\omega_V^{\otimes r}$ is trivial as a $G$-equivariant line bundle,
and hence descends to a line bundle
\[
  \scL := (\pi_*\omega_V^{\otimes r})^G
\]
on $X$.
By the definition of $B$, we have
$\scL \cong \scO_X(r(K_X+B))$.
In particular, $r(K_X+B)$ is Cartier.
The descent also gives
\[
  \Tot(\scL) \cong \Tot(\omega_V^{\otimes r})/G.
\]

The fiberwise scaling defines $\mu_r$-actions on $\wh Y$ and
$\wh X$, since it commutes with $G$ on $\Tot(\omega_V)$.
Taking $r$-th tensor powers gives the finite quotient morphisms
\begin{equation}\label{eq:powers}
\begin{aligned}
 \rho_Y:&\ \wh Y\lto\wh Y_r:=\wh Y/\mu_r
               \simeq\Tot(\omega_Y^{\otimes r}),\\
 \rho_X:&\ \wh X\lto\wh X_r:=\wh X/\mu_r
               \simeq (\Tot(\omega_V)/\mu_r)/G\simeq \Tot(\scL).
\end{aligned}
\end{equation}

The birational map $\fhat$ is $\mu_r$-equivariant and hence
induces a rational map $\fhat_r:\wh Y_r\dto\wh X_r$.
We thus obtain a commutative diagram of rational maps
\begin{equation}\label{eq:diagram}
\begin{tikzcd}
 \wh{Y} \arrow[r,dashed,"\fhat"] \arrow[d,"\rho_Y"'] & \wh{X} \arrow[d,"\rho_X"]\\
 \wh{Y}_r \arrow[r,dashed,"\fhat_r"] & \wh{X}_r.
\end{tikzcd}
\end{equation}

\begin{proposition}\label{prop:regularity}
For any resolution $f:Y\to X$, the following are equivalent:
\begin{enumerate}
\item $Y$ is dominated over $X$ by the maximal resolution $Y_{\max}$ of $(X,B)$;
\item $\fhat_r:\wh{Y}_r\dto \wh{X}_r$ is regular;
\item $\fhat:\wh{Y}\dto \wh{X}$ is regular.
\end{enumerate}
When they hold, $\fhat$ is crepant and its restriction to the zero section is $Y\to X$.
\end{proposition}
\begin{proof}
The rational map $\fhat_r$ is induced by the natural rational
homomorphism $\omega_Y^{\otimes r}\dto f^*\scL$ and the projection $\Tot(f^*\scL)\to \Tot(\scL)$
since they coincide on an open set.
By \eqref{eq:disc}, we have
\[
 f^*\bigl(r(K_X+B)\bigr)-rK_Y
 =rB_Y-r\sum_E a_EE.
\]
Thus $\fhat_r$ is regular precisely when this divisor is effective.
Since $B_Y$ is effective and has no exceptional components,
this is equivalent to $a_E\leq0$ for every $E$, and hence to (1)
by \eqref{eq:max}.

(3)$\Rightarrow$(2) follows from the fact that the morphism $\fhat$ is $\mu_r$-equivariant
and hence descends to $\fhat_r:\wh Y_r\to\wh X_r$.
For (2)$\Rightarrow$(3), since $\wh X$ is the integral closure of
$\wh X_r$ in $\bC(\wh Y)$ and $\wh Y$ is normal, the morphism
$\fhat_r\circ\rho_Y$ lifts uniquely to $\fhat:\wh Y\to\wh X$.

Finally, $\omega_{\wh Y}$ has a natural trivialization since $\wh Y=\Tot(\omega_Y)$.
It agrees over $X^\circ$ with the trivialization of
$\omega_{\wh X}$ induced by $\wh G\subset\SL(\wh V)$.
Thus $K_{\wh Y}=\fhat^*K_{\wh X}=0$, proving crepancy.
The restriction to the zero section agrees with $Y\to X\hto \wh{X}$ on a dense open subset, and therefore everywhere by separatedness.
\end{proof}

In the rest of this subsection, we prove the equivalence of (2) and (3)
in \cref{thm:canonical-criterion}.

\begin{lemma}\label{lem:terminalization}
Let $q:U\to T$ be a crepant (but not necessarily proper) birational morphism of quasi-projective
varieties, with $U$ smooth and $T$ canonical.
Then there is a projective crepant $\bQ$-factorial terminalization
$h:W\to T$ such that $U$ is an open subset of $W$ and $h|_U=q$.
\end{lemma}
\begin{proof}
Let $\ol U$ be a projective compactification of $U$ and let
$\Gamma$ be the closure of the graph of $q$ in $\ol U\times T$.
Choose a resolution $Z\to\Gamma$ which is an isomorphism over $U$.
Then the composite $g:Z\to\Gamma\to T$ is a projective birational morphism extending $q$.
Since $T$ is canonical and $q$ is crepant, we have
\[
  K_Z=g^*K_T+D,\qquad D\geq0,\qquad \Supp D\cap U=\varnothing,
\]
where $D$ is $g$-exceptional.

Run a $K_Z$-MMP over $T$ with
scaling of an ample divisor, which terminates with a minimal model
\cite[Corollary 1.4.2]{BCHM}.
Since $K_Z\equiv_T D$, every $K_Z$-negative curve
contracted at the first step lies in $\Supp D$.
The first step is therefore an isomorphism on $U$, and the
same argument applies at each subsequent step.

Let $h:W\to T$ be the resulting $\bQ$-factorial terminal model.
The divisor $K_W-h^*K_T$ is effective, $h$-exceptional and
$h$-nef, hence zero by the negativity lemma \cite[Lemma 3.39]{KM}.
\end{proof}

\begin{proposition}\label{prop:surface-compactification}
The rational map $\fhat:\wh Y\dto\wh X$ is regular if and only if
there exist a projective crepant resolution $h:W\to\wh X$ and an open
immersion $i:\wh Y\hookrightarrow W$ such that $h\circ i=\fhat$.
For any such $h$ and $i$, the image of the zero section $Y$ is the
strict transform of $X$ in $W$.
\end{proposition}
\begin{proof}
The existence of such $h$ and $i$ implies that $\fhat$ is regular.
Conversely, suppose that $\fhat$ is regular.
By \cref{prop:regularity}, $\fhat$ is crepant, and hence extends to a projective crepant $\bQ$-factorial terminalization $W\to\wh X$ by \cref{lem:terminalization}.
On the other hand, $\Xhat$ admits a crepant resolution $W'$ by \cite{BKR}.
Since $W$ and $W'$ are connected by a sequence of flops \cite[Theorem 1]{Kawamata}, $W$ is smooth by \cite[Theorem 2.4]{Kollar}.

For any such $h$ and $i$, the induced map $Y\hookrightarrow W$ is a
closed immersion since $Y\to X$ is proper.
Since $h$ is an isomorphism over $\Xhat|_{X^\circ}$, $Y$ is the strict transform of $X$.
\end{proof}

\begin{remark}\label{rem:ishii-canonical-bundle}
For abelian $G$, Ishii compactifies $\fhat$ to obtain a projective toric crepant resolution of $\Tot(\omega_V)/G\cong \bC^3/G$ by explicitly giving a fan
\cite[Theorem 5 and Proposition 2]{Ishii}.
For arbitrary $G$, \cref{prop:surface-compactification} gives a more geometric construction of a projective crepant resolution extending $\fhat$.
\end{remark}

\subsection{Moduli of \texorpdfstring{$G$}{G}-constellations and Ishii's conjecture}
\label{sec:yamagishi-preliminaries}
We now complete the proof of \cref{thm:canonical-criterion}
and hence of \cref{thm:main}. We first recall the notation and
results of Craw--Ishii \cite[\S2.1]{CrawIshii} and Yamagishi
\cite{Yamagishi}.

A $G$-constellation on $V$ is a $0$-dimensional $G$-equivariant coherent sheaf $F$ with $H^0(F)\simeq\Reg$ as a representation of $G$. 
We use parameters
\[
 \Theta(G)=\{\theta\in\Hom_{\bZ}(R(G),\bQ)\mid \theta(\Reg)=0\}.
\]
For $\theta\in \Theta(G)$, a $G$-constellation $F$ is $\theta$-stable (resp.\ $\theta$-semistable)
if $\theta(H^0(F'))>0$ (resp.\ $\geq 0$) for each nonzero proper equivariant subsheaf $F'\subset F$ \cite[Definition 1.1]{King}.
We say that $\theta\in \Theta(G)$ is generic if every $\theta$-semistable $G$-constellation is $\theta$-stable.
For generic $\theta$, the moduli space $\scM_\theta(V)$ has a universal family up to tensoring by a line bundle from the base.
We fix a normalization of a universal family so that the trivial-representation summand is $\scO$.

For the three-dimensional moduli spaces, we use the notation
$\wh{G}\subset\SL(\wh{V})$ and $\wh{X}=\wh{V}/G$.
We identify $\Theta(\wh G)$ with $\Theta(G)$ via $G\simeq\wh G$.

For a generic parameter, $\scM_\theta(V)$ is a smooth
resolution of $X$ by \cite[Theorem 3]{Ishii}.
For generic $\theta$, $\scM_\theta(\wh V)\to\wh X$
is a crepant resolution \cite[Theorem 2.5]{CrawIshii}.
Yamagishi proves the
converse:
\begin{theorem}[{\cite[Theorem 1.1]{Yamagishi}}]\label{thm:yamagishi-moduli}
Let $G\subset SL_3(\bC)$ be any finite subgroup.
Then, for any projective crepant resolution $W\to \bC^3/G$,
we have $W\cong\scM_\theta(\bC^3)$ over $\bC^3/G$
for some generic $\theta\in\Theta(G)$.
\end{theorem}

The following lemma follows from the argument in \cite[Lemma 1]{Ishii}. 
We provide a proof here for the reader's convenience.

\begin{lemma}\label{lem:moduli}
Let $G\subset\GL_2(\bC)$ be any finite subgroup.
Then, the GIT wall-and-chamber structure on $\Theta(G)$
for $\wh V$ is a refinement of that for $V$.
In particular, any generic $\theta\in\Theta(G)$ for $\wh V$ is also generic for $V$.
Moreover, for such $\theta$, we have a natural closed immersion
\[
 \scM_\theta(V)\hto\scM_\theta(\wh V)
\]
whose image is the strict transform of $X\subset\wh X$.
\end{lemma}
\begin{proof}
Let $i\colon V\hookrightarrow\wh V$ be the zero section.
For any $G$-constellation $F$ on $V$, the $G$-equivariant
submodules of $F$ and $i_*F$ are the same.
In particular, $F$ is $\theta$-(semi)stable if and only if
$i_*F$ is $\theta$-(semi)stable.
This implies that any GIT chamber for $\wh V$ is contained
in a GIT chamber for $V$.

Let $\theta\in\Theta(G)$ be generic for $\wh V$.
Then, we can identify $\scM_\theta(V)$ with the closed
subscheme of $\scM_\theta(\wh V)$ defined by the vanishing
of the action of the fiber coordinate on the universal family.
Since $\scM_\theta(V)$ is irreducible and the above closed
immersion coincides with $X\hookrightarrow\wh X$ over
the free-orbit locus of $X$, the claim follows.
\end{proof}

\begin{proof}[Proof of \cref{thm:canonical-criterion}]
The implication (4)$\Rightarrow$(1) is due to Ishii
\cite[Proposition 1]{Ishii}. Alternatively, assume (4) and choose a
rational parameter $\theta$ generic on $\wh V$ in the surface
chamber presenting $Y$. Put $W:=\scM_\theta(\wh V)$.
By \cref{lem:moduli}, $Y$ is the strict transform of $X$ in $W$.
By \cref{prop:forgetful}(1), whose proof is independent of this theorem,
$Y$ is dominated by $Y_{\max}$, proving (1).

The equivalences (1)$\Leftrightarrow$(2)$\Leftrightarrow$(3) have
already been proved in \cref{prop:regularity,prop:surface-compactification}.
It remains to show (3)$\Rightarrow$(4).

Assume (3), and let $h:W\to\wh X$ and $i:\wh Y\hookrightarrow W$ be as in (3).
By \cref{prop:surface-compactification}, the zero section $Y$ is the reduced closed strict transform of $X$ in $W$. \cref{thm:yamagishi-moduli} gives a generic $\theta$ and an isomorphism over $\wh{X}$,
\[
 W\simeq \scM_\theta(\wh{V}).
\]
By \cref{lem:moduli}, $\scM_\theta(V)$ is the same reduced closed strict transform. Hence $Y\simeq \scM_\theta(V)$ over $X$, proving (4) and thus \cref{thm:main}.
\end{proof}

\section{Wall-crossings for surface contractions}\label{sec:wallcrossing}
In \cref{sec:canonical-moduli}, we realized a prescribed resolution as
a moduli space: first, embed the given surface into a crepant resolution using \cref{prop:regularity,prop:surface-compactification}, then, apply Yamagishi's realization theorem,
and finally, restrict back to the surface by \cref{lem:moduli}.
Here we apply the same strategy to realize prescribed surface contractions by variation of GIT.
We lift them to contractions of crepant threefolds by \cref{prop:lift},
apply Yamagishi's VGIT realization results recalled in
\cref{prop:yamagishi-vgit}, and restrict back to the surfaces using
\cref{lem:zero-action-vgit}. 
This construction gives the moduli
presentations of normal targets and the wall-crossing
realization theorems (\cref{thm:path,thm:contraction}).

%Throughout this section, let $Y\to X$ be a resolution dominated by $Y_{\max}$, and put $\wh{Y}:=\Tot(\omega_Y)$. 

\subsection{Review of threefold wall-crossing results}\label{sec:vgit-preliminaries}
Throughout this subsection, let $U:=\bC^3$, let
$H\subset\SL(U)$ be an arbitrary finite subgroup, and set $T:=U/H$.
We recall the threefold wall-crossing results of Craw--Ishii and
Yamagishi \cite{CrawIshii,Yamagishi}.

Write $\scM_\theta(U)$ for the full coarse moduli scheme of
$\theta$-semistable $H$-constellations.
Let $\frakM_\theta(U)$ be the \emph{coherent component} (cf.~\cite[\S4]{CrawMaclaganThomas}),
the reduced closure of the free-orbit locus in $\scM_\theta(U)$, and let
$\frakM_\theta(U)^\nu$ be its normalization.
For a generic parameter these spaces are smooth and irreducible,
so all three coincide.
Since the moduli space $\scM_\theta(U)$ is constant as $\theta$
varies in a chamber $C$, we denote it by $\scM_C(U)$.

For a chamber $C$ and a rational parameter $\theta_0\in\ol C$,
the VGIT morphism factors uniquely through $\frakM_{\theta_0}(U)^\nu$
\cite[Definition 3.4]{CrawIshii},
\cite[\S4, before Lemma 4.2]{Yamagishi}.
For rational parameters $\theta_\pm$ in two adjacent chambers and
$\theta_0$ in the relative interior of their common wall, the wall
contractions fit into the diagram
\begin{equation}\label{eq:threefold-wall-contractions}
\begin{tikzcd}[column sep=large]
 \scM_{\theta_+}(U)
 \arrow[r,"\alpha_+"]
 & \frakM_{\theta_0}(U)^\nu
 \arrow[d,"\nu"]
 & \scM_{\theta_-}(U)
 \arrow[l,"\alpha_-"']\\
 & \frakM_{\theta_0}(U).
\end{tikzcd}
\end{equation}
Here $\nu$ is the normalization morphism, and $\alpha_\pm$ factor
the VGIT morphisms to $\scM_{\theta_0}(U)$.

We follow the terminology of \cite[Definition 3.5]{CrawIshii}.
A wall is of \emph{Type~0} if the contractions $\alpha_\pm$ in
\eqref{eq:threefold-wall-contractions} are isomorphisms.
Crossing such a wall preserves the variety over $T$ but may
change its universal family of $H$-constellations.
A threefold wall contraction is of \emph{Type~I} if it is small,
of \emph{Type~II} if it contracts a divisor to a point, and of
\emph{Type~III} if it contracts a divisor to a curve.

For a chamber $C$ presenting $W$, define the linearization map
\[
 L_C:\Theta_{\bR}(H)\lto\Pic(W)_{\bR},\qquad
 \eta\longmapsto
 \sum_{\rho\in\Irr(H)}\eta(\rho)[\det\scR_{C,\rho}],
\]
where $\scR_{C,\rho}$ is the normalized tautological bundle
associated to $\rho$. The class $L_C(\eta)$ is ample over $T$
for $\eta\in C$ and
nef over $T$ for rational $\eta\in\ol C$.

Let $W\to T$ be a projective crepant resolution and fix a King
chamber $C_0$ presenting $W$ over $T$.
We denote by $\scrC_0$ the set of chambers reachable from $C_0$ by finitely many Type~0 wall-crossings.
For each $C\in\scrC_0$, we identify $\scM_C(U)$ with $W$ as varieties over $T$.

We recall two consequences of Yamagishi's analysis of
wall-crossings \cite{Yamagishi}.

\begin{proposition}\label{prop:yamagishi-vgit}
\begin{enumerate}
\item Every projective extremal flop
\[
  W\xto{a}Z\xleftarrow{a^+}W^+
\]
over $T$ is realized by crossing a wall of some $C\in\scrC_0$.
More precisely, for some chamber $C^+$ adjacent to $C$ and
some rational parameter $\theta_0$ in the relative interior
of their common wall, the diagram
\[
  \scM_C(U)\longrightarrow
  \frakM_{\theta_0}(U)^\nu
  \longleftarrow\scM_{C^+}(U)
\]
is isomorphic over $T$ to the given flop diagram.

\item Every projective birational contraction $g:W\to Z$ over $T$,
with $Z$ normal and projective over $T$, is isomorphic over $T$
to the VGIT contraction
\[
  \scM_C(U)\longrightarrow\frakM_{\theta_0}(U)^\nu
\]
for some $C\in\scrC_0$ and some rational $\theta_0\in\ol C$.
Let $F$ be the smallest face of $\ol C$ containing $\theta_0$.
The same holds for every rational parameter in the relative
interior of $F$.
\end{enumerate}
\end{proposition}

For part~(2), we use the following description of the nef cone,
which is essentially contained in the proof of \cite[(4.12)]{Yamagishi}.

\begin{lemma}\label{lem:type-zero-nef-cover}
We have
\[
  \Nef(W/T)=\bigcup_{C\in\scrC_0}L_C(\ol C).
\]
\end{lemma}
\begin{proof}
Let $F^i\subset K(W)_{\bR}$ be the subspace spanned by coherent
sheaves supported in codimension at least $i$. By
\cite[Corollary 5.2 and (5.2)]{CrawIshii}, the Fourier--Mukai
isomorphism and the inverse determinant give a factorization
\begin{equation}\label{eq:linearization-factorization}
 \Theta_{\bR}(H)\xrightarrow[\sim]{\phi_C^*}F^1
 \xto{p}F^1/F^2\simeq\Pic(W)_{\bR},
 \qquad L_C=p\circ\phi_C^*.
\end{equation}
Here $p$ is the quotient map, followed by the inverse-determinant
identification with the Picard group. In particular, $L_C$ is
surjective. This argument does not require $H$ to be abelian.

We follow the proof of \cite[(4.12)]{Yamagishi}, based on
\cite[Proposition 8.2]{CrawIshii}.
Put $K_C=\phi_C^*(\ol C)$ and let $\Lambda=\Pic^c(W)$ be the subgroup
of $\Pic(W)$ generated by compact divisors. Set
\[
 \mathcal K_0
 :=\bigcup_{C\in\scrC_0,\ L\in\Lambda}L\otimes K_C.
\]
The argument in \cite[proof of (4.12)]{Yamagishi} shows that these
cones are locally finite over $p^{-1}(\Amp(W/T))$.

Suppose $p^{-1}(\Amp(W/T))\not\subset\mathcal K_0$.
By local finiteness, we can choose a boundary point $\xi$ of
$\mathcal K_0$ in this open set, lying in the relative interior
of a facet of some $L\otimes K_C$.
Since $p(\xi)$ is ample, the wall contraction is an isomorphism,
so the wall is of Type~0
\cite[Lemma 3.3 and Definition 3.5]{CrawIshii}.
Thus the adjacent chamber $C'$ belongs to $\scrC_0$.
By \cite[Proposition 4.13]{Yamagishi}, $\xi$ is an interior point of
$(L\otimes K_C)\cup(L'\otimes K_{C'})$ for some $L'\in\Lambda$,
contrary to its being a boundary point of $\mathcal K_0$.

Tensoring by $L\in\Lambda$ does not change the image under $p$, so
$\bigcup_{C\in\scrC_0}L_C(\ol C)$ contains $\Amp(W/T)$.
It is a finite union of closed polyhedral cones in $\Nef(W/T)$,
so it equals $\Nef(W/T)$.
\end{proof}

\begin{proof}[Proof of \cref{prop:yamagishi-vgit}]
\noindent(1)
The construction in the proof of \cite[Theorem 4.1]{Yamagishi}
starts at $C_0$ and crosses only Type~0 walls before the final
wall. By \cite[Lemma 4.3]{Yamagishi}, the upper row of
\eqref{eq:threefold-wall-contractions} for this last wall
is the given flop over $T$.

\medskip
\noindent(2)
Let $A$ be a relatively ample line bundle on $Z$ over $T$.
By \cref{lem:type-zero-nef-cover}, there exist $C\in\scrC_0$
and a parameter $\theta_0\in\ol C$ such that
\[
  L_C(\theta_0)=[g^*A].
\]
Here we may take $\theta_0$ rational since both $\ol C$ and
$L_C$ are rational.

By \cite[Lemma 4.2]{Yamagishi}, the VGIT contraction at
$\theta_0$ is therefore isomorphic to $g$ over $T$.
The semistable locus, and hence the contraction, is constant
on the relative interior of $F$.
\end{proof}

\begin{corollary}\label{cor:threefold-normal-models}
Let $g:Z\to T$ be a projective birational morphism with $Z$ normal.
Then $Z\simeq\frakM_\theta(U)^\nu$ over $T$ for some King
parameter $\theta$ if and only if $Z$ is dominated over $T$
by a projective crepant resolution of $T$.

These conditions are also equivalent to $g$ being crepant.
\end{corollary}
\begin{proof}
If $Z\simeq\frakM_\theta(U)^\nu$, choose a chamber $C$ with
$\theta\in\ol C$. The projective crepant resolution
$\scM_C(U)\to T$ factors through the VGIT morphism
$\scM_C(U)\to Z$.
Conversely, let $W\to T$ be a projective crepant resolution
dominating $Z$. By \cref{thm:yamagishi-moduli}, we may choose
a chamber presenting $W$ and apply \cref{prop:yamagishi-vgit}(2)
to $W\to Z$.

For the last assertion, if $W\to T$ is a crepant resolution
factoring through $Z$, pushing forward $K_W$ to $Z$ gives
$K_Z=g^*K_T$. Conversely, if $g$ is crepant, then $Z$ is
Gorenstein canonical. Applying \cref{lem:terminalization} to
the inclusion of the smooth locus of $Z$ gives a projective
crepant $\bQ$-factorial terminalization $W\to Z$.
The composite $W\to T$ is crepant, so $W$ is smooth by the
same flop argument as in the proof of
\cref{prop:surface-compactification}.
\end{proof}

\subsection{Canonical bundles and wall-crossings}\label{sec:forgetful}
We return to the situation where $G\subset\GL(V)$ is a finite
subgroup with $V=\bC^2$ and $\Ghat\subset SL(\Vhat)$ acts on
$\Vhat=\Tot(\omega_V)$.
In this subsection, we first prove the converse of
\cref{prop:surface-compactification} and then study the
relationship between the wall-crossing phenomena for
$\scM_\theta(V)$ and $\scM_\theta(\Vhat)$ via the above
closed immersion.

\begin{proposition}\label{prop:forgetful}
Let $h:W\to\wh X$ be any projective crepant resolution and
$Y\subset W$ the strict transform of $X$.
Then, we have the following:
\begin{enumerate}
\item The restriction $f:=h|_Y:Y\to X$ is a resolution
dominated by $Y_{\max}$.
\item The natural $\bC^*$-action on $\Xhat=\Tot(\omega_V)/G$
given by the fiberwise scaling lifts to a $\bC^*$-action on $W$
such that $Y$ is a connected component of the fixed locus
$W^{\bC^*}$.
\item The attracting locus of $Y$
\[
 W_Y^+:=\{w\in W\mid\lim_{\lambda\to0}\lambda\cdot w\in Y\}
\]
is an open neighborhood of $Y$ in $W$ and we have an
isomorphism
\[
 W_Y^+\cong\Tot(\omega_Y)
\]
under which $Y$ is identified with the zero section and
the limit morphism $p:W_Y^+\to Y$ with the bundle projection.
\end{enumerate}
\end{proposition}
\begin{proof}
\noindent(2)
The fiberwise $\bC^*$-action on $\Vhat=\Tot(\omega_V)$
commutes with $G$ and hence descends to $\Xhat$.
By \cite[Proposition 6.1.1]{Grab}, this action lifts uniquely
to $W$.
Alternatively, one can obtain the lift from
\cref{thm:yamagishi-moduli} by scaling the fiber coordinate.

Let $X^\circ\subset X$ be the free-orbit locus.
Since $h$ is an equivariant isomorphism over
$\Xhat|_{X^\circ}$, we have
\[
  W^{\bC^*}\cap h^{-1}(\Xhat|_{X^\circ})=h^{-1}(X^\circ).
\]
Taking the closure, we see that $Y$ is an irreducible
component of $W^{\bC^*}$, and hence a connected component
by the smoothness of the fixed locus.

\medskip
\noindent(3)
By the properness of $h$, the limit as $\lambda\to 0$
exists for every point of $W$, as it does on $\wh X$.
It follows from \cite[Theorem 4.1]{BialynickiBirula}
that $W_Y^+$ is locally closed in $W$ and that
$p\colon W_Y^+\to Y$ is an affine bundle.
Since $W_Y^+$ contains $h^{-1}(\Xhat|_{X^\circ})$,
it is open in $W$ and $p$ has relative dimension one.
With $Y$ as the zero section, this bundle is naturally
isomorphic to $N_{Y/W}$, which is isomorphic to $\omega_Y$
by adjunction.

\medskip
\noindent(1)
Since $Y$ is smooth by (2), the restriction
$f\colon Y\to X$ is a resolution.
By (3), the composite $\Tot(\omega_Y)\simeq W_Y^+\hookrightarrow W \xto{h}\wh X$ 
gives a regular extension of $\fhat$.
Thus $Y$ is dominated by $Y_{\max}$ by
\cref{prop:regularity}.
\end{proof}

The next lemma shows that the embedding $\scM_\theta(V)\hookrightarrow\scM_\theta(\Vhat)$ in
\cref{lem:moduli} is compatible with VGIT, including passage to
the normalized coherent components at non-generic parameters.

\begin{lemma}\label{lem:zero-action-vgit}
Let $\theta$ be rational and generic on $\wh V$, and let $\theta_0$
be a rational parameter in the closure of its chamber.
The contractions induced by VGIT fit into a commutative diagram
\[
\begin{tikzcd}[column sep=large]
 \scM_\theta(V)\arrow[r,"\alpha_V"]\arrow[d,hook]
 &\frakM_{\theta_0}(V)^\nu\arrow[r]\arrow[d,hook]
 &\scM_{\theta_0}(V)\arrow[d,hook]\\
 \scM_\theta(\wh V)\arrow[r,"\alpha_{\wh V}"']
 &\frakM_{\theta_0}(\wh V)^\nu\arrow[r]
 &\scM_{\theta_0}(\wh V),
\end{tikzcd}
\]
where all vertical arrows are closed immersions obtained by letting
the fiber coordinate act as zero, and the right horizontal arrows are the
normalization morphisms followed by the inclusions of the coherent
components. The image of the middle vertical arrow is the strict
transform of $X$ in $\frakM_{\theta_0}(\wh V)^\nu$.
If $\theta_0$ lies in the surface chamber containing $\theta$,
we understand $\alpha_V$ to be the identity.
\end{lemma}
\begin{proof}
For $Q=V$ or $\wh V$, let $\scN_Q$ be the affine scheme of
$G$-equivariant $\bC[Q]$-module structures on $\Reg$ as in \cite[\S2.1]{CrawIshii}.
The group $\Gamma:=\Aut_G(\Reg)/\bC^*$ acts on $\scN_Q$ by change of basis.
We embed $\Gamma$-equivariantly $\scN_V$ in $\scN_{\wh V}$ by letting the fiber coordinate act as zero. 
We also have a $\Gamma$-equivariant retraction $\scN_{\wh V}\to \scN_V$ by forgetting the fiber coordinate action.
Taking $\Proj$ for the characters corresponding to $\theta$
and $\theta_0$ gives the two outer closed immersions.

Let $\nu:Z\to\frakM_{\theta_0}(\wh V)$ be the normalization
and $S\subset Z$ the strict transform of $X$.
Over the free-orbit locus $X^\circ\subset X$, we identify
$Z$ with $\wh X|_{X^\circ}$ and $S$ with its zero section.
Since $\frakM_{\theta_0}(V)$ is the reduced closure of $X^\circ$
in $\scM_{\theta_0}(V)$, the restriction of $\nu$ to $S$ is
a finite birational morphism
\[
  S\longrightarrow\frakM_{\theta_0}(V).
\]
Thus, it suffices to show that $S$ is normal. 

Let $\chi$ be the character corresponding to $\theta_0$ after taking suitable multiples. 
We view $f\in\bC[\scN_V]_{\chi^m}$, $m>0$, as a semi-invariant on $\scN_{\wh V}$ by pulling back along the retraction. 
By varying $f$, the affine open sets
\[
  U_f:=D_+(f)\cap\frakM_{\theta_0}(\wh V)
\]
cover a neighborhood of $\frakM_{\theta_0}(V)$.

Since $f$ is invariant under the fiberwise $\bC^*$-action,
the limit as $t\to0$ preserves $\{f\neq0\}$.
Thus the $\bC^*$-action extends to $\bA^1\times U_f\to U_f$
and to
$\bA^1\times U_f^\nu\to U_f^\nu$, by the universal property of normalization.
Under the identification $Z|_{X^\circ}\simeq\wh X|_{X^\circ}$, the limit morphism
\[
  U_f^\nu\longrightarrow U_f^\nu,\qquad
  x\longmapsto\lim_{t\to0}t\cdot x
\]
is the projection onto the zero section over $X^\circ$.
By density, $U_f^\nu\to S\cap U_f^\nu$ is a retraction, and thus $S\cap U_f^\nu$ is normal.

It follows that $\nu|_S$ is the normalization of
$\frakM_{\theta_0}(V)$, giving the middle closed immersion.
The two squares commute since they do over $X^\circ$.
\end{proof}

\begin{lemma}\label{lem:surface-wall-curves}
In the notation of \cref{lem:zero-action-vgit}, let $C$ be the
threefold chamber containing $\theta$ and suppose that $\theta_0$
lies in the relative interior of a wall of $C$. Write
\[
  g:=\alpha_V\colon Y\to S,\qquad
  q:=\alpha_{\wh V}\colon W\to Z.
\]
\begin{enumerate}
\item If $g$ is not an isomorphism, its exceptional locus
consists of a single smooth rational curve $E$.
\item In this case, write $E^2=-n$ and let $D$ be the closure
of $\Tot(\omega_Y|_E)$ in $W$ under the open immersion of
\cref{prop:forgetful}(3).
The type of $q$ in the sense of \cite[Definition 3.5]{CrawIshii}
is determined by $n$ as follows.
\[
\begin{array}{c|ccc}
 & \Exc(q) & \dim q(\Exc(q)) & \text{type of }q\\ \hline
 n=1    & E & 0 & \mathrm{I}\\
 n=2    & D & 1 & \mathrm{III}\\
 n\geq3 & D & 0 & \mathrm{II}
\end{array}
\]
\end{enumerate}
\end{lemma}
\begin{proof}
\noindent(1)
Suppose that $g$ is not an isomorphism. Since $S$ is normal,
$g$ contracts a curve $E$.
Let $H$ be the hyperplane spanned by the wall.
By GIT, $L_C(H)$ is numerically trivial over $Z$.
Since $L_C$ is surjective by \eqref{eq:linearization-factorization}
and $q$ contracts $E$, we have $\rho(W/Z)=1$.

For $D$ as in (2), we have $D|_Y=E$ and hence
\[
  D\cdot E=E^2<0.
\]
Every curve contracted by $q$ is numerically a positive multiple
of $E$ over $Z$ and hence has negative intersection with $D$.
Thus $\Exc(q)\subset D$.
In particular, $E\subset\Exc(g)\subset D\cap Y=E$.
Since $X$ is a quotient surface, $E$ is a smooth rational curve.

\medskip
\noindent(2)
By adjunction,
\[
  Y\cdot E=K_Y\cdot E=-2-E^2=n-2.
\]
In particular, $L:=\omega_Y|_E\simeq\scO_{\bP^1}(n-2)$.

Suppose $n=1$. Then $Y\cdot E<0$, so every curve contracted
by $q$ is contained in $Y$, as in (1).
Hence $\Exc(q)=E$.

Suppose $n\geq2$. For each $s\in H^0(E,L)$, the graph
$\Gamma_s\subset\Tot(L)$ is algebraically equivalent to $E$ by scaling.
Since $q$ contracts $E$, it also contracts $\Gamma_s$.
As $L$ is globally generated, these graphs cover $\Tot(L)$,
and hence $D\subset\Exc(q)$.
Together with (1), this gives $\Exc(q)=D$.

If $n\geq3$, every section of $L$ has a zero, so
$\Gamma_s$ meets $E$ for every $s$.
Thus $q(\Gamma_s)=q(E)$, and hence $q(D)=q(E)$.

Finally, suppose $n=2$. Since $Y\cdot E=0$ and
$\rho(W/Z)=1$, the divisor $Y$ is numerically trivial over $Z$.
If $q$ contracted $D$ to a point, then $D$ would be projective
and $Y|_D$ would be numerically trivial.
This is impossible since $Y|_D=E$ is a nonzero effective
Cartier divisor on $D$.
Hence $q(D)$ is a curve.
\end{proof}

We now classify surface wall-crossings by restricting the
threefold wall contractions to the strict transforms of $X$.
\begin{proposition}\label{prop:surface-wall-types}\label{thm:surface-wall-types}
Let $\wh C_\pm$ be two adjacent GIT chambers for $\wh V$
and $\eta$ a rational point in the relative interior of the
common wall. We set
\[
\begin{aligned}
 Y_\pm&:=\scM_{\wh C_\pm}(V), & W_\pm&:=\scM_{\wh C_\pm}(\wh V),\\
 S&:=\frakM_\eta(V)^\nu, & Z&:=\frakM_\eta(\wh V)^\nu.
\end{aligned}
\]
By \cref{lem:zero-action-vgit}, we have the following
commutative diagram:
\[
\begin{tikzcd}[column sep=large]
 Y_-\arrow[r,"g_-"]\arrow[d,hook]
 &S\arrow[d,hook]
 &Y_+\arrow[l,"g_+"']\arrow[d,hook]\\
 W_-\arrow[r,"q_-"']&Z&W_+\arrow[l,"q_+"] .
\end{tikzcd}
\]
Then, up to exchanging $\wh C_+$ and $\wh C_-$, we have
one of the following:
\begin{enumerate}
\item Both $g_-$ and $g_+$ are isomorphisms.
\item $g_-$ is a contraction of a $(-1)$-curve $E$ and
$g_+$ is an isomorphism.
In this case, the flop $W_-\dto W_+$ is locally the Atiyah
flop of $E$.
\item Both $g_-$ and $g_+$ are minimal resolutions of $S$
contracting a single $(-n)$-curve for some $n\geq 2$
common to both resolutions.
\end{enumerate}
Moreover, any wall-crossing for $V$ is obtained in this way.
\end{proposition}
\begin{proof}
Suppose that (1) does not hold. By exchanging $\wh C_+$
and $\wh C_-$ if necessary, we may assume that $g_-$
contracts a curve $E$. By \cref{lem:surface-wall-curves},
$E$ is the only curve contracted by $g_-$.

First, suppose that $E^2\leq -2$. Then, $S$ is singular
and $g_-$ is the minimal resolution of $S$.
Since $g_+$ factors through $g_-$ and contracts at most
one curve by \cref{lem:surface-wall-curves}, $g_+$ is also
the minimal resolution of $S$. Hence, we have (3).

Next, suppose that $E^2=-1$.
By \cref{lem:surface-wall-curves}(2), we have
$\Exc(q_-)=E$. In particular, by
\cite[Lemma 4.3 and the proof of Theorem 4.1]{Yamagishi},
the wall-crossing $W_-\dto W_+$ is the flop of $E$.
Since $\Tot(\omega_{Y_-})$ is an open neighborhood of
$Y_-$ in $W_-$ by \cref{prop:forgetful}, we have
\[
 N_{E/W_-}\simeq N_{E/Y_-}\oplus\omega_{Y_-}|_E
 \simeq\scO_{\bP^1}(-1)^{\oplus2}.
\]
Hence, the flop is locally the Atiyah flop.
Here, we note that in the common blowup of $W_-$ and $W_+$,
the strict transform of $Y_-$ intersects the exceptional
divisor $\bP^1\times\bP^1$ along a fiber of the projection
to the flopped curve.
In particular, the restriction of the flop to $Y_-$ is
the contraction of $E$ and the flopped curve intersects
$Y_+$ at a single point. This implies that $g_+$ is an
isomorphism. Hence, we have (2).

For the last statement, let $C_\pm$ be any two adjacent
GIT chambers for $V$ with the common wall $H$.
By \cref{lem:moduli}, we can take two adjacent GIT chambers
$\wh C_\pm$ for $\wh V$ such that $\wh C_\pm\subset C_\pm$
and the common wall $\wh H$ is contained in $H$.
By taking any rational point $\eta$ in the relative interior
of $\wh H$, we obtain the wall-crossing for $V$ associated
to $H$ as the upper row of the above diagram.
\end{proof}

For abelian groups, the cases $n\geq3$ in \cref{lem:surface-wall-curves}(2) are ruled out:
\begin{corollary}\label{cor:abelian-wall-curves}
With the notation of \cref{thm:surface-wall-types}, assume that
$G$ is abelian. Each nontrivial contraction $g_\pm$ contracts
a single $(-1)$-curve or $(-2)$-curve.
In particular, $S$ is smooth or has a unique singular point,
of type $A_1$.
\end{corollary}
\begin{proof}
For abelian $G$, there are no threefold Type~II walls
\cite[Proposition 3.8]{CrawIshii}.
By \cref{lem:moduli,lem:zero-action-vgit} and
\cref{lem:surface-wall-curves}(2), this excludes $n\geq3$
in \cref{thm:surface-wall-types}.
If $S$ is singular, its minimal resolution therefore has a single
exceptional $(-2)$-curve, so $S$ has a unique singular point of type $A_1$.
\end{proof}

\begin{remark}\label{rem:type-II-walls}
To the author's knowledge, no examples of threefold Type~II walls are known.
In view of \cref{lem:surface-wall-curves}(2), the author expects the conclusion of \cref{cor:abelian-wall-curves} to hold for non-abelian $G$ as well.
\end{remark}

\subsection{Lifting contractions}
Throughout this subsection, let $u:Y\to X$ be a resolution.
As in \cref{sec:canonical-moduli}, put $\wh Y:=\Tot(\omega_Y)$ and let
$\uhat:\wh Y\dto\wh X$ be the natural birational map induced by $u$.

\begin{proposition}\label{prop:lift}
Let $f:Y\to Y'$ be a projective birational morphism over $X$,
where $Y'$ is normal and projective over $X$.
Let $h:W\to\wh X$ be a projective crepant resolution containing $\wh Y$
as an open subset, with $h|_{\wh Y}=\uhat$. Then there exists a sequence
\[
  W\dto\wt W\xto{g}Z
\]
of projective flops over $\wh X$ disjoint from $\wh Y$,
followed by a projective birational contraction $g$ with
connected fibers.
The threefold $\wt W$ is smooth and crepant over $\wh X$,
and there is a commutative diagram
\[
\begin{tikzcd}
 Y\arrow[r,"f"]\arrow[d,hook]
 &Y'\arrow[d,hook,"\iota"]\\
 \wt W\arrow[r,"g"']&Z,
\end{tikzcd}
\]
where $\iota$ identifies $Y'$ with the strict transform
of $X$ in $Z$.
\end{proposition}

\begin{proof}
Let $p:\wh Y\to Y$ be the projection.
We take a sufficiently ample line bundle $A$ on $Y'$ over $X$
such that the section ring of $A$ is generated by
$s_1,\ldots,s_r\in H^0(Y',A)$ over $\bC[X]$.

Since $W$ is smooth, we can extend the linear system
\[
  \langle p^*f^*s_1,\ldots,p^*f^*s_r\rangle_{\bC}
  \subset H^0(\wh Y,p^*f^*A)
\]
to a movable linear system $\Lambda$ on $W$.
Indeed, we can extend $p^*f^*A$ and its sections to $W$
by allowing poles along $W\setminus\wh Y$ and then remove
the fixed part, which is supported on $W\setminus\wh Y$.
Let $D$ be a general member of $\Lambda$.
We run the $(K_W+\varepsilon D)$-MMP over $\wh X$ for
$0<\varepsilon\ll1$.
Since $K_W\sim_{\wh X}0$, any curve contracted in the first
step has negative intersection with $D$.
In particular, such a curve is contained in
$\operatorname{Bs}(\Lambda)$.
Since $\Lambda$ is movable and base-point-free on $\wh Y$,
the first step is a flop disjoint from $\wh Y$.
By \cite[Theorem 2.4]{Kollar}, the flop preserves smoothness
and the strict transform of $\Lambda$ is again movable
and base-point-free on $\wh Y$.
Hence, we can apply the same argument at each step.

Let $\wt W$ be the resulting smooth crepant model and
$\wt D$ the strict transform of $D$.
Then, $\wt D$ is nef over $\wh X$ and hence semiample
by the base-point-free theorem \cite[Theorem 3.24]{KM}.
Let
\[
  g:\wt W\longrightarrow
  Z:=\Proj\bigoplus_{m\geq0}
  H^0(\wt W,\scO_{\wt W}(m\wt D))
\]
be the associated contraction.

Since each $f^*s_i$ extends to $\wt W$ and the map
$\bC[\wh X]\to\bC[X]$ is surjective, we have the following
surjection of graded rings by restriction:
\[
\begin{aligned}
  \bigoplus_{m\geq0}H^0(\wt W,\scO_{\wt W}(m\wt D))
  \twoheadrightarrow
  \bigoplus_{m\geq0}H^0(Y,f^*A^{\otimes m})
  \simeq
  \bigoplus_{m\geq0}H^0(Y',A^{\otimes m}).
\end{aligned}
\]
Here, we used $f_*\scO_Y=\scO_{Y'}$ for the last isomorphism.
By taking $\Proj$, we obtain a closed immersion
$\iota:Y'\hookrightarrow Z$ such that $g|_Y=\iota\circ f$.
The image of $\iota$ is the strict transform of $X$.
\end{proof}

\begin{remark}\label{rem:lift-exceptional-locus}
The contraction $g$ in \cref{prop:lift} need not be small since $g$ may also contract curves or divisors outside $\wh Y=\Tot(\omega_Y)$.
In fact, even when $f$ contracts a single curve, there are cases where every
possible choice of $g$ is non-extremal and has a reducible exceptional locus.
For example, let $G=\frac14(1,1)$, with $\wh G=\frac14(1,1,2)$.
Then $Y=\Tot_E(\scO_E(-4))$, with $E\simeq\bP^1$, embeds into
$W=\Tot(\omega_{\bF_2})$. 
For the toric description, see \cite[\S4.3.2--\S4.3.5]{BruzzoFinoFreGrassiMarkushevich}.
We explain that any contraction of $W$ contracting $E$ must have two exceptional prime divisors.
Let $s$ be the negative section of $\bF_2$ and $\ell$ a ruling fiber.
Since $E$ is a section of $\bF_2$ disjoint from $s$,
we have $[E]=[s]+2[\ell]$.
Moreover, we can see that the classes $[s]$ and $[\ell]$ generate the two extremal rays of
$\ol{\mathrm{NE}}(W/\wh X)$ and that the extremal contractions are divisorial, with
the exceptional divisors $\bP^1\times\bA^1$ and $\bF_2$, respectively.
Thus there are no flops over $\wh X$ starting from $W$.
Since $[E]=[s]+2[\ell]$, any contraction of $E$ contracts both rays,
and its exceptional locus contains both divisors.
\end{remark}

\begin{corollary}\label{prop:prescribed-flop}
Let $f:Y\to Y'$ be the blowdown of a $(-1)$-curve $E$ over $X$.
Let $h:W\to\wh X$ be a projective crepant resolution containing $\wh Y$
as an open subset, with $h|_{\wh Y}=\uhat$. Then there exists a sequence of
projective extremal flops $W\dto\wt W$
disjoint from $\wh Y$, followed by an Atiyah flop fitting in the following commutative diagram
\[
\begin{tikzcd}[column sep=large]
 Y\arrow[r,"f"]\arrow[d,hook]
 &Y'\arrow[d,hook]
 &Y'\arrow[l,"\mathrm{id}"']\arrow[d,hook]\\
 \wt W\arrow[r,"q"']
 &Z_E
 &W^+\arrow[l,"q^+"].
\end{tikzcd}
\]
Here $\Exc(q)=E$, and the vertical arrows are closed
immersions identifying the surfaces with the strict
transforms of $X$.
\end{corollary}
\begin{proof}
By applying \cref{prop:lift} to $f$, we obtain a contraction
$g:\wt W\to Z$.
By the adjunction formula, we have
\[
 Y\cdot E=K_Y\cdot E=-1.
\]
Here, we note that any curve $\ell$ contracted by $g$ with
$Y\cdot\ell<0$ is contained in $Y$.
In particular, since $g|_Y=f$, we have $\ell=E$.

For $0<\delta<1$, the pair $(\wt W,\delta Y)$ is klt and
we have $K_{\wt W}+\delta Y\equiv_Z\delta Y$.
Hence, by the relative cone and contraction theorems, we obtain
a $(K_{\wt W}+\delta Y)$-negative extremal contraction
$q:\wt W\to Z_E$ over $Z$.
By the above observation, we have $\Exc(q)=E$.

Since $q$ is a small crepant contraction, there exists a
projective flop of $q$.
Since $\wh Y=\Tot(\omega_Y)$ is still an open subset of
$\wt W$, by the same calculation as in the proof of
\cref{prop:surface-wall-types}(2), the flop is the Atiyah
flop of $E$ and its restriction to $Y$ is the contraction $f$.
\end{proof}

\subsection{Proofs of the wall-crossing theorems}

Let $Y\to X$ be a resolution dominated by $Y_{\max}$ and fix a
King chamber $C_0$ presenting $Y$ over $X$.
Denote by $\scrC_0(Y)$ the set of surface chambers reachable from
$C_0$ by finitely many Type~0 wall-crossings.
For each $C\in\scrC_0(Y)$, we identify $\scM_C(V)$ with $Y$ over $X$.

The following theorem is the surface analogue of
\cref{prop:yamagishi-vgit}(1).

\begin{theorem}\label{thm:path}
Let $f:Y\to Y'$ be any elementary blowdown over $X$.
Then, $f$ is realized as a wall-crossing for some
$C\in\scrC_0(Y)$.
More precisely, there exist a GIT chamber $C^+$ adjacent
to $C$ and a rational point $\theta_0$ in the relative
interior of the common wall such that the diagram
\[
  \scM_C(V)\longrightarrow
  \frakM_{\theta_0}(V)^\nu
  \longleftarrow\scM_{C^+}(V)
\]
is isomorphic over $X$ to
\[
  Y\xto{f}Y'\xleftarrow{\mathrm{id}}Y'.
\]
In particular, starting from $C_0$, we can realize any
prescribed finite sequence of elementary blowdowns over $X$
as a sequence of wall-crossings.
\end{theorem}
\begin{proof}
We take a GIT chamber $\wh C_0$ for $\wh V$ contained
in $C_0$ and set $W:=\scM_{\wh C_0}(\wh V)$.
By \cref{prop:forgetful}(3), $W$ contains
$\wh Y=\Tot(\omega_Y)$ as an open subset.
By \cref{prop:prescribed-flop}, after a finite sequence
of flops disjoint from $\wh Y$, we can perform the Atiyah
flop inducing $f$.

Starting from $\wh C_0$, we apply
\cref{prop:yamagishi-vgit}(1) to each flop successively,
including the last Atiyah flop.
Here, we only need to cross walls of Type~0 for $\wh V$
before each flop.

By \cref{lem:moduli}, any two adjacent GIT chambers for
$\wh V$ are contained in the same or two adjacent GIT
chambers for $V$.
Since all the flops except the last one are disjoint from
$\wh Y$, the restrictions of the corresponding wall
contractions to the surfaces are isomorphisms.
The same is true for walls of Type~0 for $\wh V$.
Hence, any wall for $V$ we cross before the last flop
is of Type~0 and the GIT chamber $C$ for $V$ just before
the last flop belongs to $\scrC_0(Y)$.
Since the last flop is the flop of the $(-1)$-curve
contracted by $f$, we obtain the desired diagram by
\cref{prop:surface-wall-types}(2).

By applying the same argument starting from $C^+$ to
the next elementary blowdown, we also obtain the latter
statement.
\end{proof}

Let $C$ be a GIT chamber for $V$ such that $\scM_C(V)\cong Y$.
We define the linearization map
\[
 L_C^Y:\Theta_{\bR}(G)\lto\Pic(Y)_{\bR},\qquad
 \eta\longmapsto
 \sum_{\rho\in\Irr(G)}\eta(\rho)[\det\scR_{C,\rho}].
\]
Let $\wh C$ be a GIT chamber for $\wh V$ contained in $C$.
By \cref{lem:moduli}, the restrictions of the normalized
tautological bundles on $\scM_{\wh C}(\wh V)$ to $Y$ coincide
with those on $Y$. In particular, we have
\[
  L_C^Y(\eta)=L_{\wh C}(\eta)|_Y.
\]

The following proposition is an analogue of
\cref{lem:type-zero-nef-cover} for surfaces.

\begin{proposition}\label{prop:surface-nef-cover}
We have
\[
  \Nef(Y/X)=\bigcup_{C\in\scrC_0(Y)}L_C^Y(\ol C).
\]
\end{proposition}
\begin{proof}
Since the right hand side is a finite union of closed rational
polyhedral cones contained in $\Nef(Y/X)$, we only have to
show that any rational ample class is contained in the right
hand side.
Let us take such a class. By rescaling, we may assume that
it is represented by a sufficiently ample line bundle $A$
on $Y$ over $X$.

As in the proof of \cref{thm:path}, we take any GIT chamber
$\wh C_0$ for $\wh V$ contained in $C_0$ and set
$W:=\scM_{\wh C_0}(\wh V)$.
Here, the existence of such a chamber follows from
\cref{lem:moduli} and $W$ contains $\wh Y=\Tot(\omega_Y)$
as an open subset by \cref{prop:forgetful}(3).
Starting from $W$, we apply the construction in the proof of
\cref{prop:lift} to $\mathrm{id}_Y$ and $A$.
Then, after a sequence of flops disjoint from $\wh Y$, we
obtain a model $\wt W$ and a nef line bundle $\wt A$ on
$\wt W$ such that $\wt A|_Y=A$.

Starting from $\wh C_0$, we realize these flops as a sequence
of wall-crossings.
By \cref{lem:type-zero-nef-cover}, by further crossing walls
of Type~0 for $\wh V$, we obtain a GIT chamber $\wh C$ such
that $\scM_{\wh C}(\wh V)\cong\wt W$ and
$L_{\wh C}(\eta)=[\wt A]$ for some rational point
$\eta\in\ol{\wh C}$.
As in the proof of \cref{thm:path}, all the induced
wall-crossings for $V$ are of Type~0.
Hence, the GIT chamber $C$ for $V$ containing $\wh C$
belongs to $\scrC_0(Y)$ and we have
\[
  L_C^Y(\eta)=L_{\wh C}(\eta)|_Y=[A].
\]
\end{proof}

\begin{remark}\label{rem:surface-wall-equation}
Let $H$ be a wall of a GIT chamber $C_-$ for $V$ and set
$Y=\scM_{C_-}(V)$.
Suppose that the VGIT morphism associated to $H$ contracts
a curve $E$. Then, we have
\[
  H=\{\eta\in\ol{C_-}:L_{C_-}^Y(\eta)\cdot E=0\}.
\]
Indeed, for any rational point $\eta$ in the relative interior
of $H$, the VGIT morphism is defined by $L_{C_-}^Y(\eta)$.
In particular, we have $L_{C_-}^Y(\eta)\cdot E=0$.
On the other hand, for any $\eta\in C_-$, we have
$L_{C_-}^Y(\eta)\cdot E>0$ by the ampleness of
$L_{C_-}^Y(\eta)$.
Hence, the kernel of the linear form
$\eta\mapsto L_{C_-}^Y(\eta)\cdot E$ coincides with the
linear span of $H$.
\end{remark}

\begin{remark}\label{rem:single-curve-face}
We note that even for a contraction of a single curve, we
may need to consider a face of codimension greater than one.
For example, let $G=\frac13(1,1)$.
Then, the minimal resolution
$Y=\Tot(\scO_{\bP^1}(-3))\to X$ contracts only the zero
section.
Since the self-intersection number of the zero section is
$-3$, this contraction cannot be realized by a wall due to
\cref{cor:abelian-wall-curves}.
In this case, the contraction is realized at $\theta=0$,
which is a face of codimension two.
\end{remark}

The following theorem is the surface analogue of
\cref{prop:yamagishi-vgit}(2).

\begin{theorem}\label{thm:contraction}
Every projective birational contraction $f:Y\to Y'$ over $X$,
with $Y'$ normal and projective over $X$, is isomorphic over $X$
to the VGIT morphism
\[
  \scM_C(V)\longrightarrow\frakM_{\theta_0}(V)^\nu
\]
for some $C\in\scrC_0(Y)$ and some rational $\theta_0\in\ol C$.
Let $F$ be the smallest face of $\ol C$ containing $\theta_0$.
The same holds for every rational parameter in the relative
interior of $F$.
\end{theorem}
\begin{proof}
Let $A$ be an ample line bundle on $Y'$ over $X$.
By \cref{prop:surface-nef-cover}, there exist $C\in\scrC_0(Y)$
and a rational parameter $\theta_0\in\ol C$ such that
\[
  L_C^Y(\theta_0)=[f^*A].
\]
Since the VGIT contraction at $\theta_0$ is defined by
$L_C^Y(\theta_0)$ (see \cite[Lemma 4.2 and its proof]{Yamagishi}
for the threefold case), it coincides with $f$.
The same holds throughout the relative interior of $F$,
since the semistable locus is constant there.
\end{proof}

\begin{remark}
While \cref{thm:contraction} also applies to an elementary blowdown,
\cref{thm:path} further assures that $F$ can be taken as a wall, and the contraction from the opposite chamber is an isomorphism.
\end{remark}

We are now in a position to prove \cref{thm:main-normal-models},
which is an analogue of \cref{cor:threefold-normal-models}
for surfaces.

\begin{corollary}[=\cref{thm:main-normal-models}]\label{cor:normal-models}
Let $f:Y\to X$ be a projective birational morphism with $Y$ normal.
Then, $Y\simeq\frakM_\theta(V)^\nu$ over $X$ for some King
parameter $\theta$ if and only if $Y$ is dominated over $X$
by the maximal resolution $Y_{\max}$ of the pair $(X,B)$.

Moreover, these conditions are equivalent to the condition
that $a(E,X,B)\leq0$ for any $f$-exceptional prime divisor
$E$ on $Y$.
\end{corollary}
\begin{proof}
Suppose that $Y\simeq\frakM_\theta(V)^\nu$.
We take a GIT chamber $C$ for $V$ such that $\theta\in\ol C$.
Then, the VGIT morphism $\scM_C(V)\to Y$ is a resolution
and $\scM_C(V)$ is dominated by $Y_{\max}$ by \cref{thm:main}.
Conversely, if $Y$ is dominated by $Y_{\max}$ over $X$,
the claim follows by applying \cref{thm:contraction} to
the morphism $Y_{\max}\to Y$.

For the latter statement, suppose that $Y$ is dominated
by $Y_{\max}$.
Then, for any $f$-exceptional prime divisor $E$ on $Y$,
we can compute $a(E,X,B)$ on $Y_{\max}$.
In particular, we have $a(E,X,B)\leq0$.

Conversely, suppose that $a(E,X,B)\leq0$ for any
$f$-exceptional prime divisor $E$ on $Y$.
Let $p:\wt Y\to Y$ be the minimal resolution and write
\[
  K_{\wt Y}+B_{\wt Y}=(f\circ p)^*(K_X+B)+D.
\]
By the assumption, we have $p_*D\leq0$.
Since $K_{\wt Y}$ is $p$-nef and $B_{\wt Y}$ contains
no $p$-exceptional curves, $D$ is also $p$-nef.
Hence, by the negativity lemma \cite[Lemma 3.39]{KM},
we have $D\leq0$.
By \eqref{eq:max}, $\wt Y$ is dominated by $Y_{\max}$
and hence so is $Y$.
\end{proof}

\begin{example}\label{ex:dihedral-faces}
For the dihedral reflection group $G$ of order $10$, we can
realize the contraction $Y_{\max}\to X$ either by two successive
wall-crossings or by passing directly to a face of codimension two.

Moduli spaces of $G$-constellations for dihedral reflection groups
have been studied by Capellan \cite{Capellan} and the author
\cite{NimuraDihedral} in dimension two, and by
Nolla de Celis--Sekiya \cite{NollaSekiya},
Wemyss \cite{WemyssHomological}, and
Bellamy--Craw--Schedler \cite{BellamyCrawSchedler} for the embedding
$G\hookrightarrow\SL_3(\bC)$ given by $V\oplus\det^{-1}$.

Here $X=\bC^2/G\simeq\bA^2$. The exceptional locus of the maximal
resolution $Y:=Y_{\max}\to X$ is a chain $E_1'\cup E_0'$ with
\[
 (E_1')^2=-1,\qquad (E_0')^2=-2,\qquad E_1'\cdot E_0'=1.
\]
Blowing down $E_1'$ gives a smooth surface $Y_1$ on which the image
of $E_0'$ is a $(-1)$-curve, which we denote again by $E_0'$.
Blowing down this curve then gives $X$.

For $\wh V=V\oplus\det^{-1}$,
\cite[Theorem 6.4(i)]{NollaSekiya} gives the following threefold
chambers. We use the same labeling
of the irreducible representations, so that
$\theta_0+\theta_1+2\theta_2+2\theta_3=0$.
\[
\begin{array}{c|l}
 \text{threefold chamber}&\text{defining inequalities}\\ \hline
 \wh C_X&\theta_1>0,\quad\theta_2>0,\quad\theta_3>0,\\
 \wh C_{Y_1}&\theta_1<0,\quad\theta_1+\theta_2>0,\quad\theta_3>0,\\
 \wh C_Y&\theta_2>0,\quad\theta_1+\theta_2<0,
             \quad\theta_1+\theta_2+\theta_3>0.
\end{array}
\]
For $S=Y,Y_1,X$, let $W_S$ be the threefold moduli space
corresponding to $\wh C_S$ and let $C_S$ be the surface chamber
containing $\wh C_S$ as in \cref{lem:moduli}.
For the fiberwise scaling action $\lambda\cdot(v,z)=(v,\lambda z)$ on
$\wh V=V\oplus\det^{-1}$, the surface $S$ is a fixed component in $W_S$
with attracting locus $\Tot(\omega_S)$ by \cref{prop:forgetful}.
The central fibers in \cref{fig:dihedral-central-fibres} are
drawn using \cite[Theorem 5.1]{NollaSekiya}.
Flopping $E_1'$ in $W_Y$ and then $E_0'$ in $W_{Y_1}$
induces the blowdowns $Y\to Y_1\to X$.
We use the same notation for strict transforms of curves under these flops.
After each flop the flopped curve meets the new surface $S$ at
a single point $p$. Its intersection with $\Tot(\omega_S)$ is
the fiber over $p$.

\begin{figure}[htbp]
\centering
\captionsetup{width={0.9\textwidth}}
\definecolor{fibreCurve}{RGB}{180,42,55}
\definecolor{sheetY}{RGB}{73,126,190}
\definecolor{sheetYone}{RGB}{232,174,61}
\definecolor{sheetX}{RGB}{57,153,130}
\usetikzlibrary{intersections}
\begin{tikzpicture}[scale=0.98, every node/.style={font=\small},
 contained/.style={draw=fibreCurve,line width=1.5pt,line cap=round},
 outside/.style={draw=black,line width=1pt,line cap=round}]
 % Adapted drawing conventions from Donovan--Wemyss, Figure 1:
 % rounded outlines and shaded sheets; each fiber component is one cubic arc.
 \foreach \s in {0,4.5,9} {
  \begin{scope}[xshift=\s cm]
   \draw[black!75,rounded corners=14pt,line width=0.6pt]
    (-1.6,-1.12)--(-0.7,-0.96)--(1.15,-1.12)--(1.72,0.2)
    --(1.48,1.92)--(0.4,1.74)--(-1.48,1.92)--(-1.8,0.7)--cycle;
  \end{scope}
 }
 % Left: E_0' and E_1' lie in Y; E_2 passes through Y at Q.
 \begin{scope}
  \coordinate (p) at (-0.55,0.15);
  \coordinate (q) at (0.65,0.15);
  \filldraw[fill=sheetY!20,draw=sheetY!70!black,rounded corners=2pt]
   (-1.48,-0.65)--(1.3,-0.65)--(1.53,0.65)--(-1.25,0.65)--cycle;
  \node at (0,2.23) {$W_Y$};
  \node at (1.06,-0.43) {$Y$};
  \draw[contained,name path=leftzero]
   (-0.80000000,0.56000000)..controls(-0.52069202,0.20692657)and(-0.33069202,-0.13974010)..(-0.23000000,-0.48000000);
  \draw[contained,name path=leftone]
   (-0.816000,0.160500)..controls(-0.256000,0.050167)and(0.304000,0.045300)..(0.864000,0.145900);
  \draw[outside,name path=lefttwo]
   (0.51392434,-0.46913659)..controls(0.33755741,0.10440925)and(0.37532352,0.73339592)..(0.62732880,1.34523680);
  \path[name intersections={of=leftzero and leftone,by=p}];
  \path[name intersections={of=leftone and lefttwo,by=q}];
  \fill (p) circle (0.045);
  \fill (q) circle (0.045);
  \node[above left] at (-0.8,0.68) {$E_0'$};
  \node[below] at (0.04,-0.04) {$E_1'$};
  \node[right] at (0.8,1.3) {$E_2$};
 \end{scope}
 % Middle: E_1 has left the sheet; E_0' is still contained in it.
 \begin{scope}[xshift=4.5cm]
  \coordinate (p) at (-0.55,0.15);
  \coordinate (q) at (0.6,1);
  \filldraw[fill=sheetYone!24,draw=sheetYone!70!black,rounded corners=2pt]
   (-1.48,-0.65)--(0.55,-0.65)--(0.8,0.65)--(-1.23,0.65)--cycle;
  \node at (0,2.23) {$W_{Y_1}$};
  \node at (0.25,-0.43) {$Y_1$};
  \draw[contained,name path=midzero]
   (-0.80000000,0.56000000)..controls(-0.52069202,0.20692657)and(-0.33069202,-0.13974010)..(-0.23000000,-0.48000000);
  \draw[outside,name path=midone]
   (-0.62000000,-0.43000000)..controls(-0.60666667,0.16954799)and(-0.17743333,0.71261466)..(0.66770000,1.19920000);
  \draw[outside,name path=midtwo]
   (0.73810000,0.50160000)..controls(0.13060000,0.68390000)and(0.13060000,1.23060000)..(0.73810000,1.65590000);
  \path[name intersections={of=midzero and midone,by=p}];
  \path[name intersections={of=midone and midtwo,by=q}];
  \fill (p) circle (0.045);
  \fill (q) circle (0.045);
  \node[above left] at (-0.8,0.68) {$E_0'$};
  \node[left] at (0,0.82) {$E_1$};
  \node[right] at (0.77,1.4) {$E_2$};
 \end{scope}
 % Right: X meets E_0 at P, away from the intersections of fiber components.
 \begin{scope}[xshift=9cm]
  \coordinate (p) at (-1,0.05);
  \coordinate (q) at (-0.5,1.1);
  \coordinate (r) at (0.65,1.05);
  \filldraw[fill=sheetX!20,draw=sheetX!70!black,rounded corners=2pt]
   (-1.48,-0.65)--(0.1,-0.65)--(0.33,0.65)--(-1.25,0.65)--cycle;
  \node at (0,2.23) {$W_X$};
  \node at (-0.15,-0.43) {$X$};
  \draw[outside,name path=rightzero]
   (-1.145700,-0.430700)..controls(-1.095233,0.323100)and(-0.817133,0.908733)..(-0.311400,1.326200);
  \draw[outside,name path=rightone]
   (-0.980000,1.040000)..controls(-0.310000,1.173333)and(0.360000,1.203333)..(1.030000,1.130000);
  \draw[outside,name path=righttwo]
   (0.73810000,0.50160000)..controls(0.13060000,0.68390000)and(0.13060000,1.23060000)..(0.73810000,1.65590000);
  \path[name path=surfaceMark] (-1.48,0.05)--(0.33,0.05);
  \path[name intersections={of=rightzero and surfaceMark,by=p}];
  \path[name intersections={of=rightzero and rightone,by=q}];
  \path[name intersections={of=rightone and righttwo,by=r}];
  \fill (p) circle (0.045);
  \fill (q) circle (0.045);
  \fill (r) circle (0.045);
  \node[left] at (-1.04,0.81) {$E_0$};
  \node[above] at (0.12,1.3) {$E_1$};
  \node[right] at (0.77,1.4) {$E_2$};
 \end{scope}
 \draw[->,dashed,thick] (1.88,0.55)--(2.6,0.55)
  node[midway,above,align=center,font=\scriptsize] {flop\\$E_1'$};
 \draw[->,dashed,thick] (6.38,0.55)--(7.1,0.55)
  node[midway,above,align=center,font=\scriptsize] {flop\\$E_0'$};
 % Induced surface morphisms.
 \node at (0,-1.73) {$Y$};
 \node at (4.5,-1.73) {$Y_1$};
 \node at (9,-1.73) {$X$};
 \draw[->,thick] (0.4,-1.73)--(4.05,-1.73)
  node[midway,above] {$E_1'$};
 \draw[->,thick] (4.95,-1.73)--(8.6,-1.73)
  node[midway,above] {$E_0'$};
\end{tikzpicture}
\caption{Central fibers of threefold crepant resolutions and strict transforms of $X$ in
\cref{ex:dihedral-faces}.
The red curves lie in the shaded surfaces. The black curves
are not contained in them. The lower row shows the blowdowns
induced by the two flops.}
\label{fig:dihedral-central-fibres}
\end{figure}
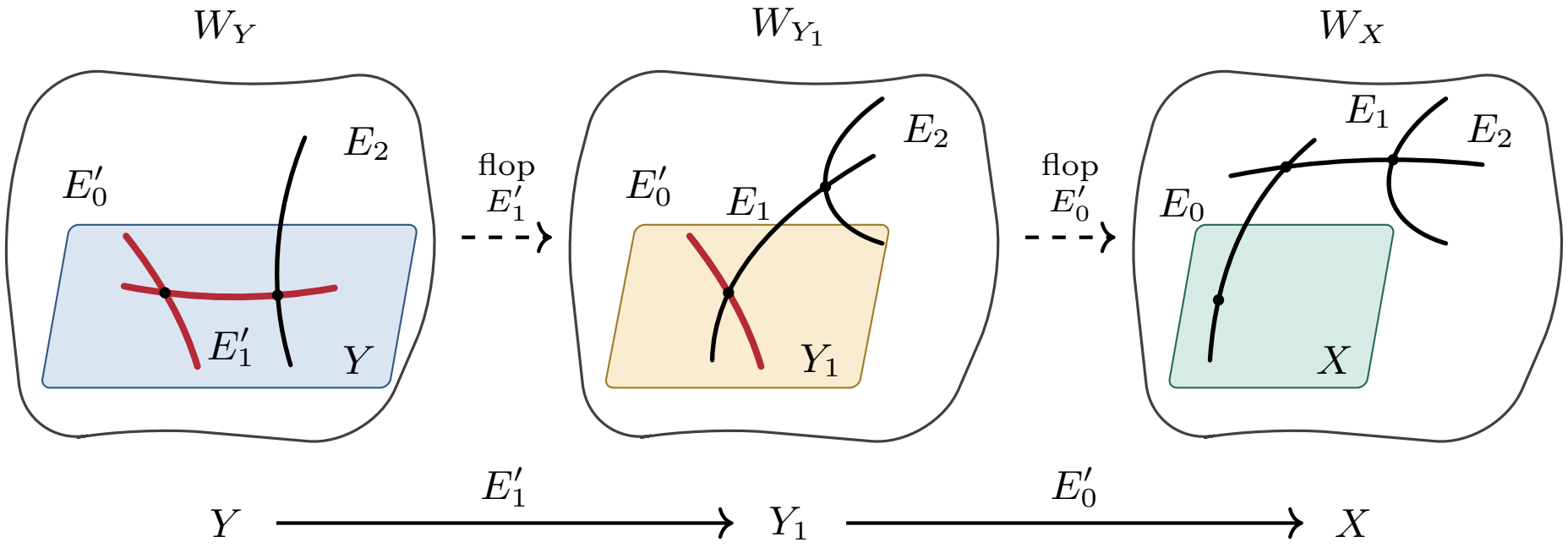

The surface and threefold chambers satisfy
\[
 C_Y=\wh C_Y,\qquad
 \wh C_{Y_1}\subsetneq C_{Y_1},\qquad
 \wh C_X\subsetneq C_X.
\]
Indeed, all three facets of $\wh C_Y$ are surface walls.
For $\theta$ in the relative interior of a facet, the VGIT morphism
from $Y$ contracts $E_0'$ if $\theta_2=0$ and $E_1'$ if
$\theta_1+\theta_2=0$.
The third facet, $\theta_1+\theta_2+\theta_3=0$, corresponds to a divisorial
contraction over the branch curve. The corresponding surface wall is of
Type~0, since neither $E_1'$ nor $E_0'$ is contracted.

We explain why the other two inclusions are strict.
Consider the wall $\theta_3=0$ of $\wh C_{Y_1}$ and the walls
$\theta_2=0$, $\theta_3=0$ of $\wh C_X$.
For each wall, let $W_S^{\mathrm{sss}}\subset W_S$ be the closed locus
of constellations that become strictly semistable at a parameter in
its relative interior.
The intersection of $W_S^{\mathrm{sss}}$ with the central fiber is the
corresponding curve: $E_2$ for the wall of $\wh C_{Y_1}$, and $E_1$
or $E_2$, respectively, for the walls of $\wh C_X$
(see \cite[Remark 2.11 and the proof of Lemma 5.18]{WemyssHomological}
and \cite[Theorem 6.12]{NollaSekiya} for the mutation).
Each of these walls gives a divisorial contraction on the threefold
\cite[\S7]{NollaSekiya}.

By \cref{fig:dihedral-central-fibres}, the corresponding curve does not meet $S$. 
Since $S$ is proper over $X$, every point of $S$ has a limit in the
fiber over the origin under the diagonal scaling action induced by
$\lambda\cdot(v,z)=(\lambda v,\lambda z)$.
The closed subset $W_S^{\mathrm{sss}}\cap S$ is invariant under this
action and is disjoint from that fiber as in \cref{fig:dihedral-central-fibres}.
Hence $W_S^{\mathrm{sss}}\cap S=\varnothing$.
Since $W_S^{\mathrm{sss}}$ is closed and invariant under the fiberwise
scaling action, we also have
$W_S^{\mathrm{sss}}\cap\Tot(\omega_S)=\varnothing$.
Thus none of these threefold walls is a wall for $V$.

We now describe how the contractions of $Y$ are realized by
variation of GIT. The relevant threefold chambers and paths are
shown in \cref{fig:dihedral-chambers}.
Along the dashed arrow, we first cross the wall
$\theta_1+\theta_2=0$ and then the wall $\theta_1=0$.
Crossing the corresponding walls for $V$ realizes the two blowdowns
$Y\to Y_1\to X$, as in \cref{thm:path}.

On the other hand, we can also contract $E_0'$ first.
In this case, we have a factorization $Y\to Z\to X$,
where $Z$ is a surface with an $A_1$ singularity.
By restricting the affine charts in
\cite[Theorem 5.1]{NollaSekiya} to $Y$, we see that the
first contraction is given by the wall of $\wh C_Y$
whose relative interior is given by
\[
 \theta_2=0,\qquad -\theta_3<\theta_1<0.
\]
By \cref{lem:surface-wall-curves}(2), the contraction of
$E_0'$ on $W_Y$ is of Type~III.
By \cref{prop:surface-wall-types}(3), both GIT chambers
for $V$ adjacent to this wall give the minimal resolution
of $Z$.

For the composition $Y\to X$, we can take the common ray
\[
 \scR=\{\theta_1=\theta_2=0,\ \theta_3\geq0\}
 \subset \ol C_Y\cap\ol C_{Y_1}\cap\ol C_X
\]
as the face in \cref{thm:contraction}.
Indeed, for any rational point
$\theta\in\operatorname{relint}(\scR)$, the VGIT morphism
$X\to\frakM_\theta(V)^\nu$ is an isomorphism since it is
a birational contraction over $X$.
Hence, the VGIT morphism $Y\to\frakM_\theta(V)^\nu$
contracts $E_1'\cup E_0'$.

\begin{figure}[htbp]
\centering
\definecolor{dihedralY}{RGB}{73,126,190}
\definecolor{dihedralYone}{RGB}{232,174,61}
\definecolor{dihedralX}{RGB}{57,153,130}
\begin{tikzpicture}[scale=0.95, every node/.style={font=\small}]
 % Linear projection: e_1=(3.4,1.2), e_2=(1.2,2.4), e_3=(0,5.6).
 % Truncate by theta_1+2 theta_2+2 theta_3=1.
 \coordinate (o) at (0,0);
 \coordinate (a) at (3.4,1.2);   % e_1
 \coordinate (b) at (0.6,1.2);   % e_2/2
 \coordinate (c) at (-2.2,1.2);  % -e_1+e_2
 \coordinate (d) at (-3.4,4.4);  % -e_1+e_3
 \coordinate (f) at (0,2.8);     % e_3/2
 % Lateral faces and the three triangular sections of the cones.
 \fill[dihedralY!8] (o)--(d)--(f)--cycle;
 \fill[dihedralY!14] (o)--(c)--(d)--cycle;
 \fill[dihedralYone!14] (o)--(b)--(c)--cycle;
 \fill[dihedralX!14] (o)--(a)--(b)--cycle;
 \fill[dihedralX!25] (a)--(b)--(f)--cycle;
 \fill[dihedralYone!28] (b)--(c)--(f)--cycle;
 \fill[dihedralY!25] (c)--(d)--(f)--cycle;
 \draw[thick] (o)--(a)--(c)--(d)--(a);
 \draw[dashed] (o)--(d);
 \draw[dashed] (o)--(c);
 \draw[dashed] (o)--(b);
 \draw[thick] (b)--(f)--(c);
 % The common ray is emphasized through the transparent truncation.
 \draw[->, very thick] (o)--(0,3.55);
 \fill (f) circle (0.04);
 \node[right] at (0.08,3.42) {$\scR$};
 \fill (o) circle (0.035);
 \node[below] at (o) {$0$};
 \node[right] at (a) {$(1,0,0)$};
 \node[left] at (c) {$(-1,1,0)$};
 \node[above left] at (d) {$(-1,0,1)$};
 \node[below right] at (b) {\scriptsize $(0,\tfrac12,0)$};
 \node at (-2.05,3.35) {$\wh C_Y$};
 \node at (-0.7,1.67) {$\wh C_{Y_1}$};
 \node at (1.4,1.67) {$\wh C_X$};
 % Routes on the truncating plane.
 \draw[->, thick, dashed,
   preaction={draw=white, line width=2.5pt, solid, arrows=-}]
   (-1.6,2.35)--(0.7,2.35);
 \draw[->, thick, densely dotted,
   preaction={draw=white, line width=2.5pt, solid, arrows=-}]
   (-1.6,2.35)--(-1.02,3.12);
 \draw[->, thick, densely dotted,
   preaction={draw=white, line width=2.5pt, solid, arrows=-}]
   (-0.86,3.335)--(-0.15,3.00);
 \fill (-0.86,3.2047) circle (0.035);
 \node[above left] at (-0.83,3.225) {$Z$};
\end{tikzpicture}

\caption{The threefold chambers in \cref{ex:dihedral-faces}.
Coordinates are $(\theta_1,\theta_2,\theta_3)$, where
$\theta_i=\theta(\rho_i)$ and
$\theta_0=-\theta_1-2\theta_2-2\theta_3$.
The three cones are truncated by
$\theta_1+2\theta_2+2\theta_3=1$, with their common ray
$\scR$.
The dashed arrow crosses the two walls giving $Y\to Y_1\to X$.
The dotted arrows indicate $Y\to Z\to X$, first reaching the
wall for $Z$ and then the common ray.}
\label{fig:dihedral-chambers}
\end{figure}
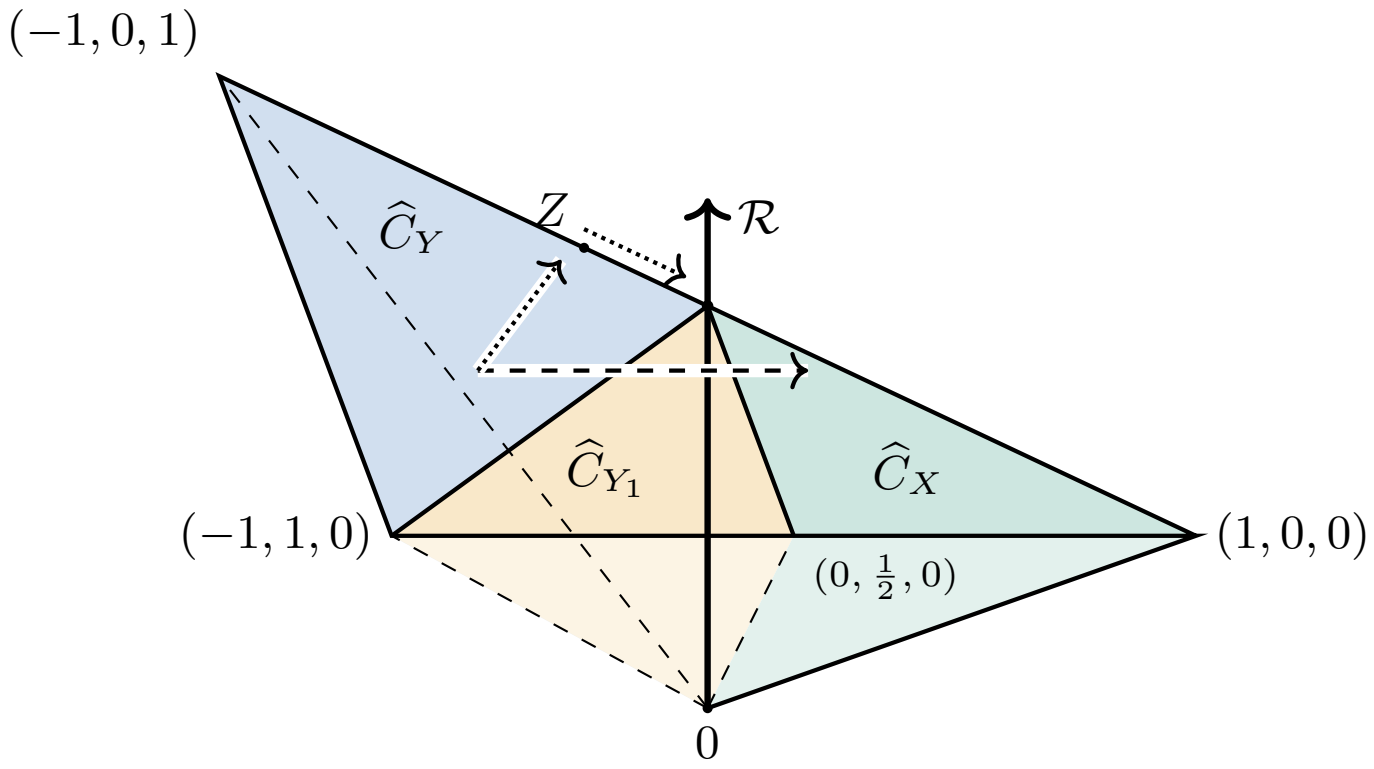
\end{example}

\end{document}